\documentclass[11pt,a4paper,twoside]{article}
\usepackage{float}
\usepackage[T1]{fontenc}
\usepackage{lmodern}
\usepackage{amsmath,amssymb,amsthm,mathtools}
\numberwithin{equation}{section}
\usepackage[margin=25mm]{geometry}
\usepackage{array,booktabs}
\usepackage{enumitem}
\usepackage{graphicx}
\usepackage{tikz}
\usetikzlibrary{arrows.meta,positioning}
\pgfdeclarelayer{background}
\pgfsetlayers{background,main}
\usepackage[hidelinks]{hyperref}

\newtheoremstyle{aomplain}{\medskipamount}{\medskipamount}{\itshape}{}{\scshape}{.}{0.5em}{}
\newtheoremstyle{aomdef}{\medskipamount}{\medskipamount}{\normalfont}{}{\scshape}{.}{0.5em}{}
\theoremstyle{aomplain}
\newtheorem{theorem}{Theorem}[section]
\newtheorem{proposition}[theorem]{Proposition}
\newtheorem{corollary}[theorem]{Corollary}
\newtheorem{lemma}[theorem]{Lemma}
\theoremstyle{aomdef}
\newtheorem{definition}[theorem]{Definition}
\newtheorem{remark}[theorem]{Remark}
\newtheorem{problem}[theorem]{Problem}
\newtheorem{conjecture}[theorem]{Conjecture}
\newtheorem{example}[theorem]{Example}
\newtheorem{hypothesis}[theorem]{Hypothesis}

\newcommand{\R}{\mathbb{R}}
\newcommand{\C}{\mathbb{C}}
\newcommand{\A}{\mathbb{A}}
\newcommand{\Q}{\mathbb{Q}}
\newcommand{\tr}{\operatorname{tr}}
\newcommand{\GL}{\mathrm{GL}}
\newcommand{\pit}{\pi^{\vee}}
\newcommand{\GR}{\Gamma_{\R}}

\newcommand{\lmin}{\lambda_{\min}}
\newcommand{\lmax}{\lambda_{\max}}
\newcommand{\Frob}{\mathrm{Frob}}
\newcommand{\Sym}{\operatorname{Sym}}

\usepackage{titlesec}
\titleformat{\section}{\normalfont\bfseries\centering}{\thesection.}{0.5em}{}
\titlespacing*{\section}{0pt}{3ex plus 1ex minus .2ex}{1.5ex plus .2ex}
\titleformat{\subsection}{\normalfont\itshape}{\thesubsection.}{0.5em}{}
\titlespacing*{\subsection}{0pt}{2ex plus .5ex minus .2ex}{1ex plus .2ex}
\titleformat{\paragraph}[runin]{\normalfont\itshape}{}{0pt}{}
\titlespacing*{\paragraph}{\parindent}{1ex plus .3ex}{0.5em}
\usepackage{fancyhdr}
\fancypagestyle{plain}{\fancyhf{}\fancyfoot[C]{\footnotesize\thepage}}
\makeatletter
\def\@maketitle{%
  \newpage\null\vskip 2em
  \begin{center}
  {\LARGE\bfseries \@title \par}%
  \vskip 1.5em
  {\large\scshape \@author \par}%
  \end{center}\par\vskip 1.5em}
\renewenvironment{abstract}{%
  \small\list{}{\leftmargin=2.5pc\rightmargin=2.5pc\listparindent=\parindent\itemindent=\listparindent}%
  \item\relax{\scshape Abstract.}\ \ignorespaces}{\endlist}
\makeatother
\newcommand{\Gt}{\widetilde{G}}
\theoremstyle{aomplain}
\newtheorem*{theoremA}{Theorem A}
\newtheorem*{theoremB}{Theorem B}

\title{Criteria for the quasi-Riemann hypothesis\\ for automorphic $L$-functions}
\hypersetup{pdftitle={Criteria for the quasi-Riemann hypothesis for automorphic L-functions}}
\author{Keiju Sono\thanks{This paper was prepared with the assistance of Claude (Anthropic); see the note on provenance at the end.}}
\date{}

\begin{document}
\maketitle

\begin{abstract}
We study the quasi-Riemann hypothesis (QRH), a weak form of the generalized Riemann hypothesis asserting a zero-free half-plane $\operatorname{Re}s>\Theta$ with some $\Theta<1$, for automorphic $L$-functions $L(s,\pi)$ of degree $\ge2$. Our main result is a matrix-valued criterion for QRH based on Rankin--Selberg theory, a matrix form of Landau's theorem. For pairwise non-isomorphic cuspidal $\pi_1,\dots,\pi_m$, the coefficients of the $L(s,\pi_i\times\pit_j)$ at each unramified prime power form a positive semi-definite matrix of rank one, without the Ramanujan conjecture. Using Landau's theorem, we show that, under a hypothesis at the ramified and archimedean places, QRH for all $L(s,\pi_i\times\pit_j)$ is equivalent to a lower bound, with the exact main term and a power-saving error, for the smallest eigenvalue of smoothed sums of these matrices over prime powers; real zeros are excluded by a lower bound alone; conversely, QRH gives a form of effective strong multiplicity one. Taking $\pi_1=\mathbf 1$ and $\pi_2=\pi$, the family contains $L(s,\pi)$. If $\pi$ satisfies the Ramanujan bound and QRH holds for $\zeta(s)$, a scalar criterion suffices: $\operatorname{Re}\sum_{m\le x}\Lambda_\pi(m)\ge-C_\varepsilon x^{\Theta+\varepsilon}$. We then discuss how the method based on the Kubota--Patterson cubic theta function, recently used for Dirichlet $L$-functions (with the reflection formula of Dunn and Radziwi\l\l{} as an input), might give such bounds in degree two. For Hecke characters of infinite order of $\Q(\sqrt{-3})$, the case of infinity type $\pm1$ has been claimed by Rubinstein and Restrepo Borrero, and we explain why the method is expected to extend to every infinity type. For a general cuspidal representation $\pi$ of $\GL_2$ we identify two obstacles: an explicit mean-square estimate for cubic Gauss sums twisted by Hecke eigenvalues, and a zero-density estimate for the twists of $\pi$, after base change to $\Q(\sqrt{-3})$, by Hecke characters of $\Q(\sqrt{-3})$. We do not prove QRH for any automorphic $L$-function of degree $\ge2$.


\end{abstract}

%%%%%%%% begin s1.tex
%======================================================
\section{Introduction}\label{sec:intro}

Let $\pi$ be a unitary cuspidal automorphic representation of $\GL_n(\A_\Q)$; for $n=2$ the reader may think of the representation attached to a holomorphic newform or a Maass newform. Its standard $L$-function is an Euler product $L(s,\pi)=\prod_pL_p(s,\pi_p)$, absolutely convergent for $\operatorname{Re}s>1$, with $L_p(s,\pi_p)=\prod_{a=1}^n(1-\alpha_a(p)p^{-s})^{-1}$ for $p$ not dividing the conductor $q(\pi)$, where the $\alpha_a(p)$ are the Satake parameters of $\pi$ at $p$ (\S\ref{subsec:aut}). For $\frac12\le\Theta<1$ we say that $L(s,\pi)$ satisfies $\mathrm{QRH}(\Theta)$ if all its non-trivial zeros have real part at most $\Theta$. The \emph{quasi-Riemann hypothesis} (QRH) for $L(s,\pi)$ asserts $\mathrm{QRH}(\Theta)$ for some $\Theta<1$. It is much weaker than the generalized Riemann hypothesis (GRH, the case $\Theta=\frac12$), but it would already give a power saving in the prime number theorem for $\pi$: 
\[
\sum_{m\le x}\Lambda_\pi(m)=O_{\pi,\varepsilon}(x^{\Theta+\varepsilon})
\]
for $\pi\ne\mathbf 1$ and every $\varepsilon>0$, where $\Lambda_\pi$ is the von Mangoldt function attached to $\pi$, defined by $-\frac{L'}{L}(s,\pi)=\sum_{m\ge1}\Lambda_\pi(m)m^{-s}$.

\paragraph{Known zero-free regions.} Classical methods give only zero-free regions of de la Vall{\'e}e Poussin type, 
\[
\operatorname{Re}s>1-c/\log(C(\pi)(|\operatorname{Im}s|+3)),
\]
sometimes with a possible exceptional real zero. In October 2026 OpenAI released manuscripts claiming zero-free half-planes $\operatorname{Re}s>\frac78$ and $\operatorname{Re}s>\frac{11}{12}$ for the Riemann zeta function $\zeta(s)$, all Dirichlet $L$-functions and all finite-order Hecke $L$-functions over $\Q(\sqrt{-3})$~\cite{OpenAI78,OpenAI1112}. The method uses cubic Gauss sums and the cubic theta function. Variants and extensions followed, including claims for Dedekind zeta functions and finite-order Hecke $L$-functions of all number fields~\cite{Kintali,Liu1,Liu2,CuretonThorner,Ji}; all of these are preprints or unpublished manuscripts. On 20 November 2026 L.~Alp{\"o}ge announced a proof of RH for $\zeta(s)$ and for Dirichlet $L$-functions, by a different, arithmetic-geometric method, released as a Lean formalization with a short note~\cite{Alpoge}; the Lean FRO and the Mathlib Initiative have certified the formal proof of RH for $\zeta(s)$~\cite{LeanFRO}; the note itself contains no written proof. Rubinstein and Restrepo Borrero~\cite{RRB} adapt the cubic-theta method to Hecke characters of $\Q(\sqrt{-3})$ of infinity type $\pm1$; apart from this, none of these works makes a claim in degree $n\ge2$.

The main result of this paper is a matrix-valued criterion for QRH based on Rankin--Selberg theory (Theorem~B below): QRH for a family of Rankin--Selberg $L$-functions is equivalent to a one-sided bound for a matrix of sums over primes. When the Ramanujan bound is known, a scalar criterion suffices (Theorem~A). We also discuss what arithmetic input such inequalities would require. We do not prove QRH for any $L$-function.

\paragraph{The case of the Riemann zeta function.} Write $\psi(x)=\sum_{m\le x}\Lambda(m)$. Von Mangoldt's explicit formula
\[
\psi(x)=x-\sum_\rho\frac{x^\rho}{\rho}-\log2\pi-\tfrac12\log(1-x^{-2})
\]
shows that a zero $\rho=\beta+i\gamma$ of $\zeta(s)$ produces an oscillating term of size about $x^\beta$ in $\psi(x)-x$. Such a term is sometimes positive and sometimes negative. So if $\psi(x)\ge x-Cx^\Theta$ for all large $x$, one expects that no zero has $\beta>\Theta$: an upper bound is not needed. Landau's theorem on Dirichlet series with non-negative coefficients (Lemma~\ref{lem:landau}) makes this precise. Thus
\[
\zeta(s)\ \text{satisfies}\ \mathrm{QRH}(\Theta+\varepsilon)\ \text{for all}\ \varepsilon>0
\iff
\psi(x)\ge x-C_\varepsilon x^{\Theta+\varepsilon}\ \text{for all}\ \varepsilon>0 .
\]
Landau's theorem needs non-negative coefficients, which $\Lambda(m)$ has but $\Lambda_\pi(m)$ in general does not. We obtain non-negative coefficients in two ways.

\paragraph{Positivity from the Riemann zeta function.} Suppose $\pi$ satisfies the \emph{Ramanujan bound} at every prime, i.e.\ the Satake parameters satisfy $|\alpha_a(p)|=1$ for $p\nmid q(\pi)$ and the analogous bound $|\beta_a(p)|\le1$ at the ramified primes (\S\ref{subsec:aut}). This is part of the generalized Ramanujan conjecture; for holomorphic newforms it is Deligne's theorem~\cite{Deligne} $|\lambda_f(p)|\le2$. It gives $|\Lambda_\pi(m)|\le n\Lambda(m)$, so $n\Lambda(m)+\operatorname{Re}\Lambda_\pi(m)\ge0$.

\begin{theoremA}[Theorem~\ref{prop:linear}]
Let $\pi\ne\mathbf 1$ be unitary cuspidal on $\GL_n(\A_\Q)$ with $|\Lambda_\pi(p^k)|\le n\log p$ for all $p$ and $k$ (the Ramanujan bound). Assume $\mathrm{QRH}(\Theta)$ for $\zeta(s)$.

Then $\mathrm{QRH}(\Theta)$ holds for $L(s,\pi)$ if and only if for every $\varepsilon>0$ there is $C_\varepsilon>0$ with
\[
\operatorname{Re}\psi_\pi(x)\ge-C_\varepsilon x^{\Theta+\varepsilon}\qquad(x\ge2),\qquad\text{where }\psi_\pi(x)=\sum_{m\le x}\Lambda_\pi(m).
\]
\end{theoremA}

For a holomorphic newform $f$ with trivial character and normalized Hecke eigenvalues $\lambda_f(p)\in[-2,2]$, the condition reads: for every $\varepsilon>0$ there is $C_\varepsilon>0$ with
\[
\sum_{p\le x}\lambda_f(p)\log p\ge-C_\varepsilon x^{\Theta+\varepsilon}.
\]

\paragraph{A matrix-valued criterion from Rankin--Selberg $L$-functions.} For Maass forms, and for $\GL_n$ with $n\ge3$, the Ramanujan bound is not known. Then we use the fact that the Rankin--Selberg $L$-function $L(s,\pi\times\pi^\vee)$ has coefficients $|\tr A_p(\pi)^k|^2\log p\ge0$ at unramified primes. More generally, take pairwise non-isomorphic $\pi_1,\dots,\pi_m$ (typically $\pi_1=\mathbf 1$, $\pi_2=\pi$) and consider all $L(s,\pi_i\times\pi_j^\vee)$ at once. Their coefficients at $p^k$ form the $m\times m$ matrix $(\log p)\,v_{p,k}v_{p,k}^*$, where $v_{p,k}=(\tr A_p(\pi_i)^k)_{i\le m}$. Summing these matrices over $p^k$ near $Y$ with a smooth weight gives the positive semi-definite matrix $G(Y)$ below, the \emph{Gram matrix} of the vectors $v_{p,k}$; its entries are the prime-side terms of the explicit formulas for the $L(s,\pi_i\times\pi_j^\vee)$ (Theorem~\ref{thm:identity}).

\begin{theoremB}[Theorem~\ref{thm:C}]
Let $\pi_1,\dots,\pi_m$ be pairwise non-isomorphic unitary cuspidal automorphic representations of $\GL_{n_i}(\A)$, let $N=\prod_iq(\pi_i)$, and let $v_{p,k}=(\tr A_p(\pi_i)^k)_{i\le m}\in\C^m$ for $p\nmid N$. For a \emph{weight} $w\in C_c^\infty((-1,1))$ with $w\ge0$, $w\not\equiv0$, and for $Y\ge1$, put
\[
G(Y)=\sum_{p\nmid N,\ k\ge1}\frac{w(\log(p^k/Y))\log p}{p^{k/2}}\,v_{p,k}v_{p,k}^*,\qquad P_w(Y)=\int_\R w(u)\Bigl(\sqrt Y e^{u/2}+\frac{e^{-u/2}}{\sqrt Y}\Bigr)du,
\]
and $\Gt(Y)=G(Y)/P_w(Y)$, so that $P_w(Y)\asymp\sqrt Y$ is the expected size of $G(Y)$. Assume Hypothesis~\ref{hyp:T}, a condition at the ramified primes and the archimedean place that follows from the generalized Ramanujan conjecture, and let $\frac12\le\Theta<1$.

Then every non-trivial zero $\rho$ of every $L(s,\pi_i\times\pi_j^\vee)$ satisfies $\operatorname{Re}\rho\le\Theta$ if and only if, for every weight $w$, there are $C_w>0$ and $Y_0$ such that
\[
\lmin\bigl(\Gt(Y)\bigr)\ge1-C_wY^{\Theta-1}\qquad(Y\ge Y_0).
\]
\end{theoremB}

Theorem~B is thus a matrix-valued form of Landau's theorem: the positivity comes from the Rankin--Selberg coefficient matrices, and the zeros of all $L(s,\pi_i\times\pi_j^\vee)$ are controlled at once. Since $L(s,\mathbf 1\times\pi^\vee)=L(s,\pi^\vee)$, Theorem~B covers $L(s,\pi)$, at the price of including $L(s,\pi\times\pi^\vee)$. Hypothesis~\ref{hyp:T} only concerns the ramified primes and the archimedean place; it holds, for example, for families of holomorphic newforms.

In both theorems the required inequality has the exact main term and a power-saving error. Analytic methods do not give this: sieve methods give lower bounds of the right order but with the wrong constant, and the best known error terms in the prime number theorem save less than any power of $x$. The inequalities therefore require a new, arithmetic input. We consider two recent sources of such input in degree one.
\begin{itemize}
\item Alp{\"o}ge's argument (\S\ref{sec:dirichlet}), which we know from his short note~\cite{Alpoge} and a third-party guide to the formalization~\cite{riemannrev}, uses theta lifts and Iwasawa theory. Proposition~\ref{prop:loss} shows that, unlike RH, QRH tolerates polynomial losses in an argument of this type.
\item For the cubic-theta method (\S\ref{sec:cubic}), the arithmetic step for $\GL_2$, holomorphic and Maass forms alike, becomes a mean-square bound for cubic Gauss sums twisted by Hecke eigenvalues (Problem~\ref{prob:cubic-gl2}). A second obstacle is in the comparison step, which needs a zero-density estimate for the twists of $\pi$, after base change to $\Q(\sqrt{-3})$, by Hecke characters of $\Q(\sqrt{-3})$, of a strength (the constant $c<6$ of \S\ref{subsec:cubic-gl2}) that we have not found in the literature.
\end{itemize}

Theorem~A is a direct form of Landau's theorem. Theorem~B combines Landau's theorem with the rank-one, positive semi-definite shape of Rankin--Selberg coefficients, which appears in recent work on zero-density estimates~\cite{DensityGLn}. We have not found a matrix-valued QRH criterion of this form in the literature, and the treatment of real zeros in Theorem~\ref{thm:C} and Proposition~\ref{prop:split} may also be new. \S\ref{sec:consequences} records the converse implication, from QRH to bounds for prime sums; a Gram-matrix argument of this kind appears in Bergeron--\c{S}eng\"un--Venkatesh~\cite[Lemma~6.12]{BSV}, unconditionally and with Brumley's effective multiplicity one as input, and explicit spanning sets of Hecke operators under GRH were obtained by Moore~\cite{Moore}. The section contains effective strong multiplicity one.

\paragraph{Status of the results.} Table~\ref{tab:status} in Appendix~\ref{app:status} lists the main statements of this paper by status: proved here, claimed by others, expected, or open.

\paragraph{Organization of the paper.} Section~\ref{sec:setting} contains background and the explicit formula in matrix form, and Section~\ref{sec:criteria} the proofs of Theorems~A and~B. Sections~\ref{sec:dirichlet}, \ref{sec:cubic} and~\ref{sec:targets} discuss the two methods above and possible extensions, at the level of their structure and partly from secondary sources. Section~\ref{sec:directions} contains analytic problems, and Section~\ref{sec:consequences} consequences of QRH.

\paragraph{Notation.} $p$ always denotes a prime, $\Lambda$ the von Mangoldt function, and $\psi(x)=\sum_{m\le x}\Lambda(m)$. For a vector $c\in\C^m$, $c^*$ is its conjugate transpose and $|c|^2=c^*c$. For a Hermitian matrix $A$, $\lmin(A)$ and $\lmax(A)$ are its smallest and largest eigenvalues and $\|A\|$ its operator norm. $f\ll g$ and $f=O(g)$ mean $|f|\le Cg$ for some constant $C$; subscripts show what $C$ depends on. Table~\ref{tab:notation} lists the symbols used most often.

\begin{table}[!ht]
\centering\small
\renewcommand{\arraystretch}{1.12}
\begin{tabular}{@{}>{\raggedright}p{0.22\linewidth}>{\raggedright}p{0.6\linewidth}l@{}}
\toprule
Symbol & Meaning & Where\tabularnewline
\midrule
$\pi$, $n$ & unitary cuspidal automorphic representation of $\GL_n(\A)$ & \S\ref{subsec:aut}\tabularnewline
$q(\pi)$, $C(\pi)$ & conductor, analytic conductor & \S\ref{subsec:aut}\tabularnewline
$\alpha_a(p)$, $A_p(\pi)$ & Satake parameters at $p\nmid q(\pi)$; $A_p(\pi)=\operatorname{diag}(\alpha_1(p),\dots,\alpha_n(p))$ & \S\ref{subsec:aut}\tabularnewline
$\Lambda_\pi$ & $-\frac{L'}L(s,\pi)=\sum_m\Lambda_\pi(m)m^{-s}$; $\Lambda_\pi(p^k)=\tr A_p(\pi)^k\log p$ for $p\nmid q(\pi)$ & \S\ref{subsec:aut}\tabularnewline
$\pit$, $L(s,\pi\times\pi'^\vee)$ & contragredient; Rankin--Selberg $L$-function & \S\ref{subsec:rs}\tabularnewline
$\Pi=(\pi_1,\dots,\pi_m)$ & family of pairwise non-isomorphic $\pi_i$ on $\GL_{n_i}(\A)$ & Def.~\ref{def:family}\tabularnewline
$N$, $Q$ & $\prod_iq(\pi_i)$; bound for the analytic conductors in $\Pi$ & Def.~\ref{def:family}\tabularnewline
$L_{ij}$, $\Lambda_{ij}$ & $L(s,\pi_i\times\pit_j)$ and its von Mangoldt function & Def.~\ref{def:family}\tabularnewline
(T1), (T2) & conditions at the archimedean place and the ramified primes & Hyp.~\ref{hyp:T}\tabularnewline
$\mathrm{QRH}(\Theta)$ & every non-trivial zero of every $L_{ij}$ has real part $\le\Theta$ & Def.~\ref{def:qrh}\tabularnewline
$v_{p,k}$ & $(\tr A_p(\pi_i)^k)_{i\le m}\in\C^m$, $p\nmid N$ & Thm.~\ref{thm:identity}\tabularnewline
$w$, $Y=e^L$ & weight in $C_c^\infty((-1,1))$, $w\ge0$, $w\not\equiv0$; centre of the window & Def.~\ref{def:window}\tabularnewline
$G(Y)$, $P_w(Y)$, $\Gt(Y)$ & Gram matrix; its expected size $\asymp\sqrt Y$; $G(Y)/P_w(Y)$ & Def.~\ref{def:window}\tabularnewline
$Z(Y)$, $\Omega(Y)$, $G_{\rm ram}(Y)$ & zero term, archimedean term, ramified term in \eqref{eq:identity} & Thm.~\ref{thm:identity}\tabularnewline
$X(\Pi)$ & least $X$ such that the $v_{p,k}$ with $p^k\le X$ span $\C^m$ & Def.~\ref{def:X}\tabularnewline
\midrule
$F$, $\mathcal O$ & $\Q(\sqrt{-3})$, $\mathbb Z[\omega]$ with $\omega=e^{2\pi i/3}$ & \S\ref{subsec:gauss}\tabularnewline
$g(c)$, $\gamma_2(c)$ & cubic Gauss sum; normalized coefficient of the cubic theta function & \S\ref{subsec:gauss}\tabularnewline
$\chi_c(m)$, $\alpha(a)$ & residue symbol; $a/|a|$ & \S\ref{subsec:outline}\tabularnewline
$\psi_u$, $\mathcal P_F$ & Kummer character; primitive finite-order Hecke characters of $F$ & \S\ref{subsec:gauss}\tabularnewline
$\beta^*$, $J_\eta(Z)$ & supremum of real parts of zeros in the family; auxiliary sum & \S\ref{subsec:outline}\tabularnewline
$B_m(Z)$, $E$ & rows; exponent in their mean square & \S\ref{subsec:outline}\tabularnewline
$\pi_F$, $c$ & base change to $F$; constant in the zero-density count & \S\ref{subsec:cubic-gl2}\tabularnewline
\bottomrule
\end{tabular}
\caption{Frequently used notation.}\label{tab:notation}
\end{table}
%%%%%%%% end s1.tex

%%%%%%%% begin s2.tex
%======================================================
\section{Background and the explicit formula}\label{sec:setting}

This section recalls what we need about automorphic $L$-functions and proves the explicit formula in the form used later. General references are~\cite[Ch.~5]{IK} for $L$-functions and~\cite{JPSS,Shahidi,MoeglinWaldspurger} for Rankin--Selberg theory.

\subsection{Automorphic representations and their $L$-functions}\label{subsec:aut}
\emph{Adeles.} The places of $\Q$ are the primes $p$ and $\infty$; we write $\Q_\infty=\R$. The \emph{adele ring} $\A=\A_\Q$ is the restricted product of the completions $\Q_v$ with respect to the subrings $\mathbb Z_p$:
\[
\A=\Bigl\{(x_v)_v\in\R\times\prod_p\Q_p:\ x_p\in\mathbb Z_p\ \text{for all but finitely many }p\Bigr\},
\]
with componentwise addition and multiplication. It is a locally compact ring when $\R\times\prod_p\mathbb Z_p$ is given the product topology and declared to be open. The field $\Q$ embeds diagonally in $\A$ as a discrete subring, and $\Q\backslash\A$ is compact. Likewise $\GL_n(\A)$ is the restricted product of the $\GL_n(\Q_v)$ with respect to the compact open subgroups $\GL_n(\mathbb Z_p)$, and $\GL_n(\Q)$ sits in it as a discrete subgroup. We put $K=\mathrm O(n)\times\prod_p\GL_n(\mathbb Z_p)$, a maximal compact subgroup of $\GL_n(\A)$.

\emph{Cusp forms.} Let $\omega$ be a unitary character of $\Q^\times\backslash\A^\times$. A \emph{cusp form} on $\GL_n(\Q)\backslash\GL_n(\A)$ with central character $\omega$ is a function $\varphi\colon\GL_n(\A)\to\C$ such that
\begin{enumerate}[label=(\roman*),itemsep=1pt]
\item $\varphi(\gamma g)=\varphi(g)$ for $\gamma\in\GL_n(\Q)$, and $\varphi(zg)=\omega(z)\varphi(g)$ for $z$ in the centre $\A^\times$;
\item $\varphi$ is smooth (in the archimedean variable, and locally constant in the finite-adelic variable), the right translates $\varphi(\cdot\,k)$, $k\in K$, span a finite-dimensional space, and $\varphi$ is annihilated by an ideal of finite codimension in the centre of the universal enveloping algebra of $\mathfrak{gl}_n(\C)$;
\item $\varphi$ is of moderate growth, and for the unipotent radical $U$ of every proper standard parabolic subgroup of $\GL_n$,
\[
\int_{U(\Q)\backslash U(\A)}\varphi(ug)\,du=0\qquad\text{for all }g\in\GL_n(\A).
\]
\end{enumerate}
The vanishing of these constant terms is the adelic form of the condition that a modular form vanishes at all cusps. Cusp forms are rapidly decreasing, hence square-integrable on $Z(\A)\GL_n(\Q)\backslash\GL_n(\A)$, where $Z\cong\GL_1$ is the centre of $\GL_n$ (the scalar matrices), so that $Z(\A)=\A^\times$. The group $\GL_n(\A)$ acts on the Hilbert space $L^2_{\rm cusp}(\omega)$ spanned by them by right translation, $(R(h)\varphi)(g)=\varphi(gh)$, and this space decomposes as a direct sum of irreducible representations, each occurring with multiplicity one. A \emph{cuspidal automorphic representation} $\pi$ of $\GL_n(\A)$ is one of these irreducible constituents (more precisely, its subspace of smooth $K$-finite vectors).

For $n=2$ this contains the classical theory. If $f$ is a newform of weight $k$, level $N$ and character $\chi$, strong approximation $\GL_2(\A)=\GL_2(\Q)\,\GL_2^+(\R)\,K_0(N)$, with $K_0(N)=\prod_pK_0(N)_p$ the adelic analogue of $\Gamma_0(N)$, allows one to define $\varphi_f(\gamma g_\infty k)=(f|_kg_\infty)(i)\,\chi(k)$, where $\chi(k)$ is $\chi$ applied to the lower right entry of $k$ modulo $N$. Then $\varphi_f$ is a cusp form, and it generates a cuspidal automorphic representation $\pi_f$. Maass forms give cusp forms in the same way.

\emph{Restricted tensor products.} An irreducible representation $\pi$ of $\GL_n(\A)$ of this kind factors as a product of local representations (Flath~\cite{Flath}; see also~\cite[Ch.~3]{Bump}). For each place $v$ there is an irreducible representation $\pi_v$ of $\GL_n(\Q_v)$ (for $v=\infty$, a $(\mathfrak g,K_\infty)$-module), and for all but finitely many $p$ the space of $\pi_p$ contains a non-zero vector $e_p$ fixed by $\GL_n(\mathbb Z_p)$, unique up to scalars; such $\pi_p$ is called \emph{unramified}. The \emph{restricted tensor product} $\bigotimes_v'\pi_v$ is spanned by the vectors $\otimes_vx_v$ with $x_p=e_p$ for all but finitely many $p$, and $\GL_n(\A)$ acts componentwise. Then $\pi\cong\bigotimes_v'\pi_v$. For $\pi_f$ the unramified primes are those not dividing $N$, and the local component $\pi_p$ there is determined by the Hecke eigenvalue of $f$ at $p$ and $\chi(p)$ (see the Satake parameters below). Thus a cuspidal representation packages the Hecke eigenvalues at all $p$, together with the data at $\infty$ and at the ramified primes, into one object.

\emph{Unramified and ramified primes.} Let $p$ be a prime. The local component $\pi_p$ is \emph{unramified} (or spherical) if its space contains a non-zero vector fixed by the maximal compact subgroup $\GL_n(\mathbb Z_p)$, and \emph{ramified} otherwise. Only finitely many $p$ are ramified. The archimedean place is treated separately and is not called ramified or unramified here.
\begin{itemize}
\item \emph{$n=1$.} A character $\chi_p$ of $\Q_p^\times$ is unramified if and only if it is trivial on $\mathbb Z_p^\times$; then it is determined by the single number $\chi_p(p)$. For the character attached to a primitive Dirichlet character $\chi$ mod $q$, the ramified primes are exactly the $p\mid q$, and $\chi_p(p)=\chi(p)$ for $p\nmid q$.
\item \emph{Unramified $\pi_p$ in general.} An unramified generic $\pi_p$ is an unramified principal series: it is induced from unramified characters $\chi_1,\dots,\chi_n$ of $\Q_p^\times$, and the numbers $\alpha_a(p)=\chi_a(p)$ determine $\pi_p$ up to their order. The fixed vector $e_p$ is an eigenvector of the Hecke operators at $p$, whose eigenvalues are, up to normalizing powers of $p$, the elementary symmetric functions of $\alpha_1(p),\dots,\alpha_n(p)$. For $\pi_f$ and $p\nmid N$ this is the statement that $T_p$ acts on $f$ by $a_f(p)=p^{\frac{k-1}2}(\alpha_1(p)+\alpha_2(p))$.
\item \emph{Ramified $\pi_p$ and the conductor.} If $\pi_p$ is ramified, there is no $\GL_n(\mathbb Z_p)$-fixed vector, but by the theory of local newforms (Casselman for $n=2$, Jacquet--Piatetski-Shapiro--Shalika in general) there is a smallest integer $c=c(\pi_p)\ge1$ such that $\pi_p$ has a non-zero vector fixed by
\[
K_1(p^{c})=\bigl\{g\in\GL_n(\mathbb Z_p):\ \text{the last row of }g\text{ is }\equiv(0,\dots,0,1)\bmod p^{c}\bigr\}.
\]
Put $c(\pi_p)=0$ if $\pi_p$ is unramified. The \emph{conductor} of $\pi$ is $q(\pi)=\prod_pp^{c(\pi_p)}$, so $\pi_p$ is unramified exactly when $p\nmid q(\pi)$. For $\pi_f$ one has $c(\pi_{f,p})=\operatorname{ord}_pN$, so $q(\pi_f)=N$ is the level, and $K_1(p^c)$ is the local analogue of $\Gamma_1(N)$.
\item \emph{Local factors at ramified primes.} At a ramified $p$ the local $L$-factor is defined by the local theory of Godement--Jacquet (or of Jacquet--Piatetski-Shapiro--Shalika for Rankin--Selberg) and has degree $<n$ in $p^{-s}$. For example, for a newform $f$ of weight $k$ with trivial character, $L_p(s,\pi_{f,p})=(1-\lambda_f(p)p^{-s})^{-1}$ with $\lambda_f(p)=\pm p^{-\frac12}$ if $p\parallel N$, and $L_p(s,\pi_{f,p})=1$ if $p^2\mid N$.
\end{itemize}
In this paper the unramified primes carry the main terms: there the coefficients $\Lambda_\pi(p^k)=\tr A_p(\pi)^k\log p$ have the rank-one structure of Theorem~\ref{thm:identity}(c). The finitely many ramified primes, those dividing $N$ in Definition~\ref{def:family}, contribute only the term $G_{\rm ram}(Y)$, which Hypothesis~\ref{hyp:T}(T2) makes negligible (Lemma~\ref{lem:small-terms}). For an Artin representation $\rho$ the same distinction is the usual one: $\rho$ is unramified at $p$ if the inertia group at $p$ acts trivially, and then $A_p=\rho(\Frob_p)$.

Since $\omega$ is unitary, the inner product of $L^2_{\rm cusp}(\omega)$ is invariant under $\GL_n(\A)$, so $\pi$ is \emph{unitary}; we only consider such $\pi$. Then every $\pi_v$ is unitary and generic.

We write $\pit$ for the \emph{contragredient} of $\pi$. For unitary $\pi$, the contragredient $\pit$ is isomorphic to the complex conjugate representation $\overline\pi$ (obtained by taking complex conjugates of the functions in $\pi$). In general $\pit$ is not isomorphic to $\pi$; when it is, $\pi$ is called \emph{self-dual}. For example, if $\pi=\pi_f$ comes from a newform $f$ with character $\chi$, then $\pit$ comes from the newform $\overline f(z)=\overline{f(-\overline z)}$ with character $\overline\chi$, and $\pi_f$ is self-dual when $\chi$ is trivial.

\emph{Satake parameters.} For $p\nmid q(\pi)$, $\pi_p$ is determined by its Satake parameter, a semisimple conjugacy class 
\[
A_p(\pi)=\operatorname{diag}(\alpha_1(p),\dots,\alpha_n(p))
\]
in $\GL_n(\C)$. Since $\pit_p\cong\overline{\pi_p}$ and $A_p(\pit)=A_p(\pi)^{-1}$,
\begin{equation}\label{eq:unitary}
\{\alpha_a(p)^{-1}\}_a=\{\overline{\alpha_a(p)}\}_a\ \ (\text{as multisets}),\qquad A_p(\pit)=\overline{A_p(\pi)}\ \ (\text{complex conjugate}) .
\end{equation}

\emph{$L$-functions.} The standard $L$-function is $L(s,\pi)=\prod_pL_p(s,\pi_p)$, where $L_p(s,\pi_p)=\det(I-A_p(\pi)p^{-s})^{-1}$ for $p\nmid q(\pi)$. For $p\mid q(\pi)$ the local factor has the form $L_p(s,\pi_p)=\prod_{a=1}^n(1-\beta_a(p)p^{-s})^{-1}$, with some of the $\beta_a(p)$ possibly zero. The product converges absolutely for $\operatorname{Re}s>1$. At the archimedean place $L_\infty(s,\pi_\infty)=\prod_{a=1}^n\GR(s+\mu_a)$ with $\GR(s)=\pi^{-s/2}\Gamma(\frac s2)$ and $\mu_a\in\C$; the $\mu_a$ are the \emph{gamma shifts}. By the theory of Godement and Jacquet, if $\pi$ is not the trivial representation $\mathbf 1$ of $\GL_1$, the completed $L$-function $\Lambda(s,\pi)=L_\infty(s,\pi_\infty)L(s,\pi)$ is entire, bounded in vertical strips, and satisfies the \emph{functional equation}
\[
\Lambda(s,\pi)=\varepsilon(\pi)q(\pi)^{\frac12-s}\Lambda(1-s,\pit),\qquad|\varepsilon(\pi)|=1 .
\]
The zeros of $\Lambda(s,\pi)$ are the \emph{non-trivial zeros} of $L(s,\pi)$; they lie in $0\le\operatorname{Re}s\le1$, and by the functional equation $\rho\mapsto1-\rho$ maps the zeros of $L(s,\pi)$ to those of $L(s,\pit)=\overline{L(\overline s,\pi)}$. Hence $\rho\mapsto1-\overline\rho$ permutes the non-trivial zeros of $L(s,\pi)$. We write 
\[
-\frac{L'}{L}(s,\pi)=\sum_{m\ge1}\Lambda_\pi(m)m^{-s}.
\]
Then $\Lambda_\pi$ is supported on prime powers, and
\[
\Lambda_\pi(p^k)=\tr A_p(\pi)^k\,\log p=\bigl(\alpha_1(p)^k+\dots+\alpha_n(p)^k\bigr)\log p\qquad(p\nmid q(\pi)).
\]
The \emph{analytic conductor} is $C(\pi)=q(\pi)\prod_a(|\mu_a|+3)$; it measures the complexity of $L(s,\pi)$ and enters all uniform estimates.

\emph{Examples.} For $n=1$, $\pi$ is a Hecke character; up to a twist by $|\cdot|^{it}$ it corresponds to a primitive Dirichlet character $\chi$, and $L(s,\pi)=L(s,\chi)$. For $n=2$, a holomorphic newform $f$ of weight $k$, level $N$ and character $\chi$, with Fourier coefficients $a_f(m)$, gives a representation $\pi_f$. For $p\nmid N$ we have
\[
\alpha_1(p)+\alpha_2(p)=\lambda_f(p):=a_f(p)p^{-(k-1)/2},\qquad\alpha_1(p)\alpha_2(p)=\chi(p),\qquad\{\mu_1,\mu_2\}=\{\tfrac{k-1}2,\tfrac{k+1}2\},
\]
so $L(s,\pi_f)=\sum_m\lambda_f(m)m^{-s}$ is the $L$-function of $f$ normalized to have its critical line at $\operatorname{Re}s=\frac12$, and $\Lambda_{\pi_f}(p)=\lambda_f(p)\log p$. A Maass newform with Laplace eigenvalue $\frac14+r^2$ gives $\{\mu_1,\mu_2\}=\{ir,-ir\}$ or $\{1+ir,1-ir\}$, depending on its parity. \emph{Strong multiplicity one} (Jacquet--Shalika, Piatetski-Shapiro) says that $\pi$ is determined by the $A_p(\pi)$ for all but finitely many $p$.

\emph{Isobaric sums.} For cuspidal $\pi_1,\pi_2$ on $\GL_{n_1}(\A)$, $\GL_{n_2}(\A)$, Langlands defined the \emph{isobaric sum} $\pi_1\boxplus\pi_2$, an automorphic representation of $\GL_{n_1+n_2}(\A)$, obtained by parabolic induction from $\pi_1\otimes\pi_2$ on the Levi subgroup $\GL_{n_1}\times\GL_{n_2}$. It is not cuspidal; it is spanned by Eisenstein series. It is characterized by
\[
A_p(\pi_1\boxplus\pi_2)=\begin{pmatrix}A_p(\pi_1)&0\\0&A_p(\pi_2)\end{pmatrix},\qquad L(s,\pi_1\boxplus\pi_2)=L(s,\pi_1)L(s,\pi_2),
\]
and 
\[
L(s,(\pi_1\boxplus\pi_2)\times\pi')=L(s,\pi_1\times\pi')L(s,\pi_2\times\pi').
\]
By Jacquet--Shalika, the cuspidal summands are determined by the sum. The simplest example is $\mathbf 1\boxplus\mathbf 1$ on $\GL_2$: $\alpha_1(p)=\alpha_2(p)=1$, so $\lambda(p)=2$, $\lambda(m)=d(m)$ is the divisor function, and $L(s,\mathbf 1\boxplus\mathbf 1)=\zeta(s)^2$. It corresponds to the Eisenstein series $E(z,\frac12)$. We use $\boxplus$ only in Appendix~\ref{app:rowenergy}.

\emph{The Ramanujan conjecture.} The \emph{generalized Ramanujan conjecture} for $\pi$ asserts that every local component $\pi_v$ is tempered; see Sarnak's survey~\cite{SarnakRamanujan}. Concretely:
\begin{itemize}
\item At $p\nmid q(\pi)$ it says $|\alpha_a(p)|=1$ for all $a$; for $\pi_f$ this is the Ramanujan--Petersson conjecture $|\lambda_f(p)|\le2$;
\item At $p\mid q(\pi)$ it implies $|\beta_a(p)|\le1$, i.e.\ $L_p(s,\pi_p)$ is holomorphic in $\operatorname{Re}s>0$;
\item At $v=\infty$ it implies $\operatorname{Re}\mu_a\ge0$; for Maass forms on $\GL_2$ this is Selberg's eigenvalue conjecture $\frac14+r^2\ge\frac14$, i.e.\ $r\in\R$.
\end{itemize}
We call the inequalities $|\alpha_a(p)|\le1$ and $|\beta_a(p)|\le1$ at all finite $p$ the \emph{Ramanujan bound} at finite places. It implies $|\Lambda_\pi(p^k)|\le n\log p$ for all $p$ and $k$. The conjecture is known for Dirichlet characters (trivially), for holomorphic newforms by Deligne's theorem~\cite{Deligne} (together with local-global compatibility at ramified primes), and for many regular algebraic $\pi$ over CM fields (e.g.~\cite{Caraiani}; at $\infty$ by Clozel's purity lemma, which says that the archimedean component of a regular algebraic cuspidal representation is tempered). It is open for Maass forms and for general $\pi$ on $\GL_n$, $n\ge3$. In general one only knows bounds towards it: $|\alpha_a(p)|\le p^{\vartheta_n}$ and $|\operatorname{Re}\mu_a|\le\vartheta_n$ with $\vartheta_n=\frac12-\frac1{n^2+1}$ (Luo--Rudnick--Sarnak~\cite{LRS}), and $\vartheta_2=\frac7{64}$ for $\GL_2$ (Kim--Sarnak~\cite{KimSarnak}).

\subsection{Rankin--Selberg $L$-functions}\label{subsec:rs}
Let $\pi,\pi'$ be unitary cuspidal on $\GL_n(\A)$ and $\GL_{n'}(\A)$. The Rankin--Selberg $L$-function $L(s,\pi\times\pi')=\prod_pL_p(s,\pi_p\times\pi'_p)$ has local factors
\[
L_p(s,\pi_p\times\pi'_p)=\prod_{a=1}^n\prod_{b=1}^{n'}\bigl(1-\alpha_a(p)\alpha'_b(p)p^{-s}\bigr)^{-1}\qquad(p\nmid q(\pi)q(\pi')),
\]
i.e.\ the Satake parameter is the tensor product $A_p(\pi)\otimes A_p(\pi')$. At the other primes $L_p=\prod_{c\le nn'}(1-\beta_c(p)p^{-s})^{-1}$ for suitable $\beta_c(p)$, defined by the local theory of Jacquet--Piatetski-Shapiro--Shalika, and 
\[
L_\infty(s,\pi_\infty\times\pi'_\infty)=\prod_{c=1}^{nn'}\GR(s+\mu_c).
\]
For two newforms $f,g$ this is, up to finitely many Euler factors and the normalization, the classical Rankin--Selberg convolution $\sum_m\lambda_f(m)\lambda_g(m)m^{-s}$ multiplied by a Dirichlet $L$-function at $2s$. We use the following facts~\cite{JPSS,Shahidi,MoeglinWaldspurger}.
\begin{enumerate}[label=(RS\arabic*)]
\item 
\[
\Lambda(s,\pi\times\pi')=L_\infty(s,\pi_\infty\times\pi'_\infty)L(s,\pi\times\pi')
\]
extends meromorphically to $\C$, is bounded in vertical strips away from its poles, and satisfies 
\[
\Lambda(s,\pi\times\pi')=\varepsilon(\pi\times\pi')q(\pi\times\pi')^{\frac12-s}\Lambda(1-s,\pit\times\pi'^{\vee})
\]
with $|\varepsilon|=1$ and $q(\pi\times\pi')\le q(\pi)^{n'}q(\pi')^{n}$.
\item $\Lambda(s,\pi\times\pi')$ is entire unless $\pi'\cong\pit$. In that case its only poles are simple poles at $s=0$ and $s=1$.
\item $L(s,\pi\times\pi')\ne0$ for $\operatorname{Re}s=1$ (Shahidi).
\item $L(s,\pi'\times\pi)=L(s,\pi\times\pi')$, and 
\[
L(s,\overline\pi\times\overline{\pi'})=\overline{L(\overline s,\pi\times\pi')},
\]
since the local factors of complex conjugate representations are complex conjugate.
\end{enumerate}
For $\pi'=\pit$ and $p\nmid q(\pi)$, \eqref{eq:unitary} gives
\[
\Lambda_{\pi\times\pit}(p^k)=\log p\sum_{a,b}\bigl(\alpha_a(p)\overline{\alpha_b(p)}\bigr)^k=\bigl|\tr A_p(\pi)^k\bigr|^2\log p\ \ge0 .
\]
For $\pi_f$ with $k=1$ this is $|\lambda_f(p)|^2\log p$. This positivity, which holds without the Ramanujan conjecture, is what Rankin--Selberg theory contributes beyond analytic continuation. Its matrix form for several $\pi_i$ is Theorem~\ref{thm:identity}(c) below.

\subsection{Families and a hypothesis at bad places}
\begin{definition}\label{def:family}
A \emph{family} is a tuple $\Pi=(\pi_1,\dots,\pi_m)$ of pairwise non-isomorphic unitary cuspidal representations $\pi_i$ of $\GL_{n_i}(\A)$. We put
\begin{align*}
&N=\textstyle\prod_iq(\pi_i),\qquad n=\max_in_i,\qquad L_{ij}(s)=L(s,\pi_i\times\pit_j),\qquad \Lambda_{ij}=\Lambda_{\pi_i\times\pit_j},\\
&Q=\max\bigl(\max_{i,j}C(L_{ij}),\ \max_iC(\pi_i),\ 3\bigr).
\end{align*}
\end{definition}

Typically $\pi_1=\mathbf 1$, so that $L_{11}(s)=\zeta(s)$ and $L_{1j}=L(s,\pit_j)$. For $\Pi=(\mathbf 1,\pi_f)$ with $f$ of trivial character the four $L$-functions are $\zeta(s)$, $L(s,f)$ (twice) and $L(s,f\times f)$, which equals $\zeta(s)L(s,\Sym^2f)$ up to finitely many Euler factors.

\begin{hypothesis}\label{hyp:T}
\leavevmode
\begin{enumerate}[label=(T\arabic*),leftmargin=*,itemsep=2pt]
\item All gamma shifts $\mu$ of all $L_{ij}$ satisfy $\operatorname{Re}\mu\ge0$.
\item For $p\mid N$, every root $\beta$ of every local polynomial
\[
L_p(s,\pi_{i,p}\times\pit_{j,p})^{-1}=\prod_\beta(1-\beta p^{-s})
\]
satisfies $|\beta|\le1$; equivalently, $|\Lambda_{ij}(p^k)|\le n_in_j\log p$ for all $k$.
\end{enumerate}
\end{hypothesis}

Hypothesis~\ref{hyp:T} concerns only the finitely many ramified primes and the archimedean place. Both conditions follow from the generalized Ramanujan conjecture for the $\pi_i$: if all $\pi_{i,v}$ are tempered, then the local Rankin--Selberg factors are holomorphic in $\operatorname{Re}s>0$, which gives (T2), and the archimedean shifts have non-negative real part, which gives (T1). It holds unconditionally in the cases of most interest here: for Dirichlet characters (the roots are values $\chi^*(p)$ of primitive characters, and $\mu\in\{0,1\}$), for Artin representations (the roots are roots of unity or $0$), and for families $\Pi=(\mathbf 1,f_1,\dots)$ of holomorphic newforms, where Deligne's theorem and local-global compatibility give the Ramanujan bound at all finite places and the archimedean shifts are visibly $\ge0$. For Maass forms on $\GL_2$, (T1) amounts to Selberg's eigenvalue conjecture for the forms involved.

Hypothesis~\ref{hyp:T} is used only to show that the archimedean and ramified terms in \eqref{eq:identity} below are negligible. (T1) can be weakened to $\operatorname{Re}\mu\ge-\frac12+\delta$ for some $\delta>0$ at the cost of constants; for $\GL_2$ this follows from the Kim--Sarnak bound, since the shifts of $L(s,\pi\times\pit)$ are differences of shifts of $\pi$ and $2\cdot\frac7{64}<\frac12$. A bound $|\beta|\le p^{2\vartheta}$ in (T2) with $\vartheta<\frac14$ would also suffice for most purposes, with weaker exponents.

\subsection{The explicit formula}
The explicit formula is an identity between a sum over the zeros of an $L$-function and a sum over prime powers, both tested against a smooth function. We use the following normalization. For real $g\in C_c^\infty(\R)$ put
\[
h(r)=\int_{-\infty}^{\infty}g(x)e^{irx}dx,\qquad H(s)=h(-i(s-\tfrac12))=\int_{-\infty}^{\infty}g(x)e^{(s-\frac12)x}dx .
\]
Then $H$ is entire, decays faster than any power of $|\operatorname{Im}s|$ in every vertical strip, and $H(\frac12+i\gamma)=h(\gamma)$. We write the non-trivial zeros as $\rho=\frac12+i\gamma$ with $\gamma\in\C$; GRH says that all $\gamma$ are real.

\begin{theorem}[Explicit formula; {\cite[Thm.~5.12]{IK}}]\label{thm:scalar}
Let $F$ be a standard or Rankin--Selberg $L$-function as above, with
\begin{itemize}
\item Conductor $q_F$ and gamma shifts $\mu_k$ with $\operatorname{Re}\mu_k>-\frac12$;
\item A pole of order $r_F\in\{0,1\}$ at $s=1$;
\item Dual $F^\vee$, whose coefficients are the complex conjugates of those of $F$: $\Lambda_{F^\vee}(m)=\overline{\Lambda_F(m)}$. (For $F=L(s,\pi\times\pi')$, $F^\vee=L(s,\pi^\vee\times\pi'^{\vee})$.)
\end{itemize}
Then
\begin{equation}\label{eq:scalar}
\sum_{\gamma}h(\gamma)=r_F\bigl(h(\tfrac i2)+h(-\tfrac i2)\bigr)+\frac1{2\pi}\int_\R h(r)\Omega_F(r)\,dr-\sum_{m\ge2}\frac{\Lambda_F(m)g(\log m)+\overline{\Lambda_F(m)}g(-\log m)}{\sqrt m},
\end{equation}
where the zeros are counted with multiplicity and 
\begin{equation}\label{eq:Omega}
\Omega_F(r)=\log q_F+\sum_k\Bigl(\frac{\GR'}{\GR}\bigl(\tfrac12+\mu_k+ir\bigr)+\frac{\GR'}{\GR}\bigl(\tfrac12+\overline{\mu_k}-ir\bigr)\Bigr).
\end{equation}

\end{theorem}
\begin{proof}
Let $\Lambda_F(s)=q_F^{s/2}\gamma_F(s)F(s)$ with $\gamma_F(s)=\prod_k\GR(s+\mu_k)$. Then $\Lambda_F(s)=\varepsilon\Lambda_{F^\vee}(1-s)$, and the zeros of $\Lambda_F$ are exactly the non-trivial zeros of $F$. Consider
\[
I=\frac1{2\pi i}\int_{(2)}\Bigl(-\frac{\Lambda_F'}{\Lambda_F}(s)\Bigr)H(s)\,ds .
\]
\emph{Prime side.} On $\operatorname{Re}s=2$, 
\[
-\frac{\Lambda_F'}{\Lambda_F}(s)=-\frac{F'}F(s)-\frac12\log q_F-\frac{\gamma_F'}{\gamma_F}(s).
\]
For $m\ge1$ Fourier inversion gives 
\[
\frac1{2\pi i}\int_{(2)}m^{-s}H(s)ds=m^{-\frac12}g(\log m):
\]
with $s=2+it$, the integral is 
\[
\frac1{2\pi}\int_{-\infty}^{\infty}\!\int_{-\infty}^{\infty}g(x)e^{(\frac32+it)x}m^{-2-it}dx\,dt=m^{-2}g(\log m)e^{\frac32\log m}.
\]
Hence
\[
I=\sum_m\frac{\Lambda_F(m)g(\log m)}{\sqrt m}-A,\qquad A=\frac1{2\pi i}\int_{(2)}\Bigl(\frac12\log q_F+\frac{\gamma_F'}{\gamma_F}(s)\Bigr)H(s)\,ds .
\]
\emph{Contour shift.} Move the line of integration to $\operatorname{Re}s=-1$. By the standard bounds for $\frac{\Lambda_F'}{\Lambda_F}$ on suitable horizontal segments~\cite[Prop.~5.7]{IK} and the rapid decay of $H$, the horizontal integrals tend to $0$. The residues of $-\frac{\Lambda_F'}{\Lambda_F}$ in $-1<\operatorname{Re}s<2$ are $-m_\rho$ at each zero $\rho$ of multiplicity $m_\rho$, and $+r_F$ at $s=0$ and $s=1$. Hence
\[
I=\frac1{2\pi i}\int_{(-1)}\Bigl(-\frac{\Lambda_F'}{\Lambda_F}(s)\Bigr)H(s)\,ds+r_F\bigl(H(1)+H(0)\bigr)-\sum_\rho H(\rho).
\]
\emph{Functional equation.} By the functional equation, 
\[
\frac{\Lambda_F'}{\Lambda_F}(s)=-\frac{\Lambda_{F^\vee}'}{\Lambda_{F^\vee}}(1-s).
\]
Substituting $s=1-u$ turns the integral over $\operatorname{Re}s=-1$ into
\[
-\frac1{2\pi i}\int_{(2)}\Bigl(-\frac{\Lambda_{F^\vee}'}{\Lambda_{F^\vee}}(u)\Bigr)H(1-u)\,du=-\sum_m\frac{\overline{\Lambda_F(m)}g(-\log m)}{\sqrt m}+\widetilde A .
\]
This uses 
\[
H(1-u)=\int_{-\infty}^{\infty}g(-x)e^{(u-\frac12)x}dx
\]
and the prime-side computation for $F^\vee$, with 
\[
\widetilde A=\frac1{2\pi i}\int_{(2)}\Bigl(\frac12\log q_F+\frac{\gamma_{F^\vee}'}{\gamma_{F^\vee}}(u)\Bigr)H(1-u)\,du.
\]

\emph{Archimedean terms.} Since $\operatorname{Re}\mu_k>-\frac12$, $\frac{\gamma_F'}{\gamma_F}$ and $\frac{\gamma_{F^\vee}'}{\gamma_{F^\vee}}$ are holomorphic in $\operatorname{Re}s\ge\frac12$, so $A$ and $\widetilde A$ may be computed on $\operatorname{Re}s=\frac12$. With $s=\frac12+ir$, using $H(\frac12+ir)=h(r)$ and $H(\frac12-ir)=h(-r)$, and that the shifts of $F^\vee$ are the $\overline{\mu_k}$, one gets 
\[
A+\widetilde A=\frac1{2\pi}\int_{-\infty}^{\infty}h(r)\Omega_F(r)dr.
\]

Combining the three expressions for $I$ and using $H(1)=h(-\frac i2)$, $H(0)=h(\frac i2)$, $H(\rho)=h(\gamma)$ gives \eqref{eq:scalar}.
\end{proof}

We also use the zero count~\cite[Prop.~5.7]{IK}: for $F$ of degree $d$, 
\[
\#\{\rho=\tfrac12+i\gamma:|\operatorname{Re}\gamma-T|\le1\}\ll_d\log(C(F)(|T|+3)).
\]

\emph{How the formula will be used.} Take $g(x)=w(x-\log Y)$ with $w\ge0$ supported in $(-1,1)$. Then the prime sum on the right of \eqref{eq:scalar} only involves $m\in(\frac Ye,eY)$; it is a smoothed version of $(\psi_F(eY)-\psi_F(Y/e))/\sqrt Y$. A zero $\rho$ contributes $h(\gamma)=H(\rho)=W(\rho)Y^{\rho-\frac12}$ on the left, where 
\[
W(s)=\int_\R w(u)e^{(s-\frac12)u}du
\]
does not depend on $Y$. So zeros with $\operatorname{Re}\rho>\Theta$ show up as terms of size $Y^{\operatorname{Re}\rho-\frac12}$, larger than $Y^{\Theta-\frac12}$, while the pole at $s=1$ gives the main term of size $\sqrt Y$.

\subsection{The matrix form}
For a family we put all the $L_{ij}$ together. Define $m\times m$ matrices $Z(h)=(Z(h)_{ij})$, $\Omega(h)=(\Omega(h)_{ij})$ and $M(m')=(M(m')_{ij})$ by
\[
Z(h)_{ij}=\sum_{\gamma\text{ for }L_{ij}}h(\gamma),\qquad \Omega(h)_{ij}=\frac1{2\pi}\int_\R h(r)\,\Omega_{L_{ij}}(r)\,dr,\qquad M(m')_{ij}=\Lambda_{ij}(m').
\]
Here $\Omega_{L_{ij}}$ is the function $\Omega_F$ of \eqref{eq:Omega} for $F=L_{ij}$, formed from the conductor and the gamma shifts of $L_{ij}$, and in $Z(h)_{ij}$ the sum runs over the non-trivial zeros $\rho=\frac12+i\gamma$ of $L_{ij}$, counted with multiplicity.

\begin{theorem}\label{thm:identity}
Let $g\in C_c^\infty(\R)$ be real, and assume that the gamma shifts of the $L_{ij}$ have real part $>-\frac12$ (e.g.\ under (T1)).

Then:
\begin{enumerate}[label=(\alph*)]
\item 
\[
Z(h)=\bigl(h(\tfrac i2)+h(-\tfrac i2)\bigr)I+\Omega(h)-\sum_{m'\ge2}\dfrac{M(m')g(\log m')+\overline{M(m')}g(-\log m')}{\sqrt{m'}},
\]
where $I$ is the $m\times m$ identity matrix.

\item $Z(h)$, $\Omega(h)$ and each $M(m')$ are Hermitian.
\item For $p\nmid N$, $M(p^k)=(\log p)\,v_{p,k}v_{p,k}^*$ with $v_{p,k}=(\tr A_p(\pi_i)^k)_{i\le m}\in\C^m$. In particular $M(p^k)$ is positive semi-definite of rank $\le1$.
\end{enumerate}
\end{theorem}
\begin{proof}
(a) Apply Theorem~\ref{thm:scalar} to each $F=L_{ij}$. Its dual is $L(s,\pit_i\times\pi_j)$, whose coefficients are $\overline{\Lambda_{ij}(m')}$ by (RS4) and $\pit\cong\overline\pi$. By (RS2), $L_{ij}$ has a pole at $s=1$ if and only if $\pit_j\cong\pit_i$, i.e.\ $i=j$, and the pole is simple. So $r_{L_{ij}}=\delta_{ij}$, which gives the scalar matrix.

(b) Since $\pi_j\cong\overline{\pit_j}$ and $\pit_i\cong\overline{\pi_i}$, (RS4) gives 
\[
L_{ji}(s)=L(s,\overline{\pit_j}\times\overline{\pi_i})=\overline{L(\overline s,\pit_j\times\pi_i)}=\overline{L(\overline s,\pi_i\times\pit_j)}=\overline{L_{ij}(\overline s)}.
\]
Hence $\Lambda_{ji}=\overline{\Lambda_{ij}}$, so $M(m')$ is Hermitian. The conductors of $L_{ij}$ and $L_{ji}$ agree and the gamma shifts are complex conjugate, so $\Omega_{L_{ji}}(r)=\overline{\Omega_{L_{ij}}(-r)}$. Since $g$ is real, $h(-r)=\overline{h(r)}$ for real $r$, hence $\Omega(h)_{ji}=\overline{\Omega(h)_{ij}}$. Finally, $\rho$ is a zero of $L_{ij}$ if and only if $\overline\rho$ is a zero of $L_{ji}$, with the same multiplicity. In terms of $\gamma$ this is $\gamma\mapsto-\overline\gamma$, and $h(-\overline\gamma)=\overline{h(\gamma)}$ for real $g$. So $Z(h)_{ji}=\overline{Z(h)_{ij}}$.

(c) For $p\nmid N$ both $\pi_{i,p}$ and $\pi_{j,p}$ are unramified, and by \eqref{eq:unitary} the Satake parameter of $\pit_{j,p}$ is $\{\overline{\alpha_{j,b}(p)}\}_b$. Taking the logarithmic derivative of the local factor,
\[
-\frac{L_p'}{L_p}(s,\pi_i\times\pit_j)=\sum_{k\ge1}\log p\sum_{a,b}\bigl(\alpha_{i,a}(p)\overline{\alpha_{j,b}(p)}\bigr)^kp^{-ks}=\sum_{k\ge1}(\log p)\,\tr A_p(\pi_i)^k\,\overline{\tr A_p(\pi_j)^k}\,p^{-ks},
\]
so $M(p^k)_{ij}=(v_{p,k})_i\overline{(v_{p,k})_j}\log p$, i.e.\ $M(p^k)=(\log p)\,v_{p,k}v_{p,k}^*$.
\end{proof}

If $\operatorname{supp}g\subset(0,\infty)$, then $g(-\log m')=0$ for $m'\ge2$, and (a) becomes
\begin{equation}\label{eq:G-identity}
\sum_{m'\ge2}\frac{g(\log m')}{\sqrt{m'}}M(m')=P_gI+\Omega(h)-Z(h),\qquad P_g=\int_{-\infty}^{\infty}g(x)(e^{x/2}+e^{-x/2})\,dx .
\end{equation}
\begin{definition}\label{def:window}
A \emph{weight} is a function $w\in C_c^\infty((-1,1))$ with $w\ge0$ and $w\not\equiv0$. For a weight $w$ and $Y=e^L\ge1$ let $g(x)=w(x-L)$, let $Z(Y)$, $\Omega(Y)$ be the matrices above for this $g$, and put
\begin{align*}
G(Y)&=\sum_{p\nmid N,\ k\ge1}\frac{w(k\log p-L)\log p}{p^{k/2}}\,v_{p,k}v_{p,k}^*, &
G_{\rm ram}(Y)&=\sum_{p\mid N,\ k\ge1}\frac{w(k\log p-L)}{p^{k/2}}\,M(p^k),\\
P_w(Y)&=\int_\R w(u)\bigl(\sqrt Ye^{u/2}+e^{-u/2}/\sqrt Y\bigr)du, &
\Gt(Y)&=\frac{G(Y)}{P_w(Y)}.
\end{align*}
We call $G(Y)$ the (unnormalized) \emph{Gram matrix} and $\Gt(Y)$ the \emph{normalized Gram matrix}. All of these depend on $w$; we write the subscript only on $P_w(Y)$, to distinguish it from primes $p$.
\end{definition}

Then $P_g=P_w(Y)\asymp\sqrt Y$, only $m'\in(\frac Ye,eY)$ occur in \eqref{eq:G-identity}, and \eqref{eq:G-identity} reads
\begin{equation}\label{eq:identity}
G(Y)=P_w(Y)I+\Omega(Y)-Z(Y)-G_{\rm ram}(Y).
\end{equation}
In words: the Gram matrix $G(Y)$ equals its expected value $P_w(Y)I$, up to a contribution $-Z(Y)$ of the zeros and two small terms. The matrix $G(Y)$ is a non-negative combination of the rank-one matrices $v_{p,k}v_{p,k}^*$, so it is positive semi-definite. For a vector $c\in\C^m$,
\[
c^*G(Y)c=\sum_{p\nmid N,\ k\ge1}\frac{w(k\log p-L)\log p}{p^{k/2}}\,\bigl|c^*v_{p,k}\bigr|^2\ \ge0 .
\]

\begin{example}\label{ex:2x2}
Let $\Pi=(\mathbf 1,\pi_f)$ with $f$ a holomorphic newform of trivial character and level $N$, so that $\lambda_f(p)\in\R$. Then $v_{p,1}=(1,\lambda_f(p))$ and, apart from the prime powers $p^k$ with $k\ge2$ (which contribute $O(1)$ by Deligne's bound),
\[
G(Y)\approx\sum_{p\nmid N}\frac{w(\log p-L)\log p}{\sqrt p}\begin{pmatrix}1&\lambda_f(p)\\ \lambda_f(p)&\lambda_f(p)^2\end{pmatrix}.
\]
For real $c=(a,b)$ we get 
\[
c^*G(Y)c\approx\sum_p\frac{w(\log p-L)\log p}{\sqrt p}(a+b\lambda_f(p))^2.
\]
The identity \eqref{eq:identity} expresses three prime number theorems at once: $\sum_{p\le x}\log p\sim x$, $\sum_{p\le x}\lambda_f(p)\log p=o(x)$ and $\sum_{p\le x}\lambda_f(p)^2\log p\sim x$. Theorem~\ref{thm:C} says that QRH for $\zeta(s)$, $L(s,f)$ and $L(s,f\times f)$ is equivalent to a lower bound $(a^2+b^2)P_w(Y)-O(Y^{\Theta-\frac12})$ for these quadratic forms.
\end{example}

\begin{lemma}\label{lem:small-terms}
Assume Hypothesis~\ref{hyp:T}, and let $Y\ge e^2$.

Then $\|\Omega(Y)\|\le Cm\log Q$ and $\|G_{\rm ram}(Y)\|\le \frac{Cm^2\log Q}{\sqrt Y}$, with $C$ depending only on $n$ and $w$.
\end{lemma}
\begin{proof}
Since $g(0)=0$ for $Y\ge e^2$, the $\log q$ part of $\Omega_{ij}(Y)$ is 
\[
\frac1{2\pi}\int_{-\infty}^{\infty}h(r)\log q\,dr=g(0)\log q=0.
\]
For $\operatorname{Re}\mu\ge0$, 
\[
\Bigl|\frac{\GR'}{\GR}\bigl(\tfrac12+\mu+ir\bigr)\Bigr|\ll\log(|\mu|+3)+\log(|r|+3),
\]
and $h$ is integrable with 
\[
\int_{-\infty}^{\infty}|h(r)|\log(|r|+3)dr\ll_w1.
\]
Hence $|\Omega_{ij}(Y)|\ll\log Q$. For $p\mid N$ at most four $k$ satisfy $p^k\in(\frac Ye,eY)$, and by (T2) each term is 
\[
\le\|w\|_\infty n^2\log p\,\Bigl(\frac Ye\Bigr)^{-\frac12}.
\]
Hence 
\[
|G_{{\rm ram},ij}(Y)|\ll\frac{\log N}{\sqrt Y}\le\frac{m\log Q}{\sqrt Y}.
\]
Finally, $\|B\|\le m\max_{i,j}|B_{ij}|$ for Hermitian $B$. Applying this to $\Omega(Y)$ and $G_{\rm ram}(Y)$ gives the two bounds.
\end{proof}

Since $G(Y)$ is a non-negative combination of the $v_{p,k}v_{p,k}^*$ with $p^k<eY$, the vectors $v_{p,k}$ with $p^k<eY$ span $\C^m$ whenever $\lmin(G(Y))>0$.

\begin{definition}\label{def:qrh}
Let $\frac12\le\Theta<1$. We say that a family $\Pi=(\pi_1,\dots,\pi_m)$ satisfies $\mathrm{QRH}(\Theta)$ if every non-trivial zero $\rho$ of every $L_{ij}$ has $\operatorname{Re}\rho\le\Theta$.
\end{definition}

By the functional equation and Theorem~\ref{thm:identity}(b), such zeros also satisfy $\operatorname{Re}\rho\ge1-\Theta$.
%%%%%%%% end s2.tex

%%%%%%%% begin s3.tex
%======================================================
\section{Zero-free half-planes and lower bounds for prime sums}\label{sec:criteria}

This section proves Theorems~A and~B of the introduction. All proofs rest on the following classical theorem of Landau.

\begin{lemma}[Landau; {\cite[Thm.~II.5b]{Widder}}]\label{lem:landau}
Let $L_0\in\R$, and let $F\colon[L_0,\infty)\to\R$ be locally integrable with $F(L)\ge0$ for all $L\ge L_0$. Suppose that $\Phi(s)=\int_{L_0}^\infty F(L)e^{-sL}dL$ converges for some real $s$. Let $\sigma_c$ be the infimum of the real $s$ for which it converges.

Then $\Phi$ is holomorphic in $\operatorname{Re}s>\sigma_c$, and if $\sigma_c>-\infty$, $\Phi$ cannot be continued holomorphically to any neighbourhood of the real point $s=\sigma_c$.
\end{lemma}

In other words: for a transform of a non-negative function, the first singularity is always on the real axis. So, to show that $\Phi$ is holomorphic in $\operatorname{Re}s>\Theta$, it suffices to check that it has a holomorphic continuation along the real segment $(\Theta,\infty)$. The same holds for Mellin transforms of non-negative functions, after the change of variables $x=e^L$.

For a general $L$-function two things change. First, the coefficients have to be made non-negative; this is done with Rankin--Selberg $L$-functions (Theorem~\ref{thm:C}) or by adding a multiple of the coefficients of $-\frac{\zeta'}{\zeta}(s)$ (Theorem~\ref{prop:linear}). Second, we do not know in advance that there are no real zeros in $(\Theta,1)$. Here the sign helps: near a real zero $\beta$ the transform behaves like $-\frac r{s-\beta}$ with $r>0$, which tends to $-\infty$ as $s\searrow\beta$, whereas the transform of a non-negative function is non-negative on the real axis. So a lower bound also excludes real zeros, provided the test vectors are chosen so that real zeros produce poles of the right sign.

Throughout the rest of the section, $\Pi$ is a family (Definition~\ref{def:family}), $w$ is a weight (Definition~\ref{def:window}), and
\[
W(s)=\int_\R w(u)e^{(s-\frac12)u}\,du,\qquad W_\pm=W(\tfrac12\pm\tfrac12)=\int_\R w(u)e^{\pm u/2}du .
\]
Since $w\ge0$, $W(\sigma)>0$ for real $\sigma$.

\subsection{A criterion with upper and lower bounds}
For a zero $\rho=\frac12+i\gamma$ we have $h(\gamma)=W(\rho)Y^{\rho-\frac12}$, so
\begin{equation}\label{eq:ZL}
Z(Y)_{ij}=\sum_{\rho\text{ zero of }L_{ij}}W(\rho)\,Y^{\rho-\frac12}.
\end{equation}

\begin{proposition}\label{prop:two-sided}
Assume Hypothesis~\ref{hyp:T}, and let $\frac12\le\Theta<1$. The following are equivalent:
\begin{enumerate}[label=(\roman*)]
\item $\Pi$ satisfies $\mathrm{QRH}(\Theta)$;
\item For every weight $w$, $\|\Gt(Y)-I\|\ll_wY^{\Theta-1}$;
\item For every weight $w$, $\|Z(Y)\|\ll_wY^{\Theta-\frac12}$.
\end{enumerate}
\end{proposition}
\begin{proof}
By \eqref{eq:identity} and Lemma~\ref{lem:small-terms}, $\|\Gt(Y)-I\|=\frac{\|Z(Y)\|}{P_w(Y)}+O(Y^{-\frac12})$ with $P_w(Y)\asymp\sqrt Y$, so it suffices to show that $\mathrm{QRH}(\Theta)$ is equivalent to $\|Z(Y)\|\ll Y^{\Theta-\frac12}$ for every $w$.

Assume (i). For every $k$, integration by parts gives $|W(\beta+it)|\ll_{w,k}(1+|t|)^{-k}$ uniformly for $0\le\beta\le1$; with the zero count, this gives $\sum_\rho|W(\rho)|<\infty$. By (i), $|Y^{\rho-\frac12}|\le Y^{\Theta-\frac12}$ for every zero $\rho$ and $Y\ge1$, and \eqref{eq:ZL} gives 
\[
|Z(Y)_{ij}|\le Y^{\Theta-\frac12}\sum_\rho|W(\rho)|.
\]

Conversely, suppose $|Z(Y)_{ij}|\le BY^{\Theta-\frac12}$ for all $Y\ge1$. Then 
\[
I(s)=\int_0^\infty Z(e^L)_{ij}e^{-(s-\frac12)L}dL
\]
converges absolutely and is holomorphic in $\operatorname{Re}s>\Theta$. For $\operatorname{Re}s>1$ we may integrate \eqref{eq:ZL} term by term and get $I(s)=\sum_\rho\frac{W(\rho)}{s-\rho}$. Since 
\[
\sum_\rho|W(\rho)|(1+|\operatorname{Im}\rho|)^{-1}<\infty,
\]
the series converges absolutely and locally uniformly on $\C$ minus the zeros. So the right side is meromorphic on $\C$; at a zero $\rho$ of multiplicity $m_\rho$ (counted $m_\rho$ times in the sum) it has a simple pole of residue $m_\rho W(\rho)$. By uniqueness of analytic continuation it equals $I(s)$ on $\operatorname{Re}s>\Theta$. So $W(\rho)=0$ for every zero with $\operatorname{Re}\rho>\Theta$. To see that this forces $\rho$ not to be a zero, fix $w_0\ge0$ in $C_c^\infty((-1,1))$ with $\int_\R w_0(u)\,du=1$ and put 
\[
w_\varepsilon(u)=\varepsilon^{-1}w_0\Bigl(\frac u\varepsilon\Bigr)
\]
for $0<\varepsilon\le1$. Then 
\[
W_\varepsilon(\rho)=\int_\R w_0(v)e^{(\rho-\frac12)\varepsilon v}dv\to1
\]
as $\varepsilon\to0$, so $W_\varepsilon(\rho)\ne0$ for small $\varepsilon$. Applying the above with $w=w_\varepsilon$ shows that $\rho$ is not a zero.
\end{proof}

In particular, GRH for $\Pi$ is equivalent to $\sup_Y\|Z(Y)\|<\infty$ for every $w$.

Proposition~\ref{prop:two-sided} needs upper and lower bounds. The next theorem shows that the lower bound alone suffices.

\subsection{A criterion with lower bounds only: Rankin--Selberg families}\label{subsec:RS}
\begin{theorem}\label{thm:C}
Assume Hypothesis~\ref{hyp:T}, and let $\frac12\le\Theta<1$. The following are equivalent:
\begin{enumerate}[label=(\roman*)]
\item $\Pi$ satisfies $\mathrm{QRH}(\Theta)$;
\item For every weight $w$ there are $B,Y_0$ such that
\begin{equation}\label{eq:one-sided}
\lmin\bigl(G(Y)\bigr)\ge P_w(Y)-B\,Y^{\Theta-\frac12}\qquad(Y\ge Y_0).
\end{equation}
\end{enumerate}
\end{theorem}
\begin{proof}
(i)$\Rightarrow$(ii) follows from Proposition~\ref{prop:two-sided}. For the converse, let $L^N_{ij}$ be $L_{ij}$ without its Euler factors at $p\mid N$, and for $c\in\C^m$ let
\[
D_c(s)=\sum_{(n,N)=1}c^*M(n)c\,n^{-s}=-\sum_{i,j}\overline{c_i}c_j\frac{(L^N_{ij})'}{L^N_{ij}}(s)\qquad(\text{complex conjugate on }c_i).
\]
For $\operatorname{Re}\rho>0$, $\rho\ne1$, let $R(\rho)$ be the matrix of orders $\operatorname{ord}_{s=\rho}L_{ij}$; its entries are non-negative integers. By (T2) the removed factors have no zeros or poles in $\operatorname{Re}s>0$. Hence in that half-plane $D_c$ has polar part $\frac{|c|^2}{s-1}$ at $s=1$ and residue $-c^*R(\rho)c$ at each zero $\rho$. Moreover $W(\beta)>0$ for real $\beta$, since $w\ge0$. The substitution $L=\log n-u$ gives 
\[
\int_{-\infty}^{\infty}w(\log n-L)n^{-\frac12}e^{-(s-\frac12)L}dL=n^{-s}W(s),
\]
hence 
\[
\int_\R c^*G(e^L)c\,e^{-(s-\frac12)L}dL=W(s)D_c(s)
\]
for $\operatorname{Re}s$ large. Let $e_i$ be the $i$-th standard basis vector of $\C^m$, $\mathrm i=\sqrt{-1}$, and
\[
\mathcal C_0=\{e_i\}\cup\{e_i+e_j,\ e_i+\mathrm ie_j:i<j\}.
\]
Any complex matrix $A$ (not necessarily Hermitian) with $c^*Ac=0$ for all $c\in\mathcal C_0$ vanishes: $c=e_i$ gives $A_{ii}=0$, and then $c=e_i+e_j$ and $c=e_i+\mathrm ie_j$ give $A_{ij}+A_{ji}=0$ and $\mathrm i(A_{ij}-A_{ji})=0$.

Fix $w$ and $c\in\mathcal C_0$, and put 
\[
F_c(L)=c^*G(e^L)c-|c|^2P_w(e^L)+B|c|^2e^{(\Theta-\frac12)L},
\]
which is $\ge0$ for $L\ge L_0$. Using $P_w(e^L)=W_+e^{L/2}+W_-e^{-L/2}$ with $W_\pm=\int_\R w(u)e^{\pm u/2}du$, we get for $\operatorname{Re}s$ large
\begin{equation}\label{eq:qrh-LF}
\int_{L_0}^\infty F_c(L)e^{-(s-\frac12)L}dL=W(s)D_c(s)-|c|^2W_+\frac{e^{-(s-1)L_0}}{s-1}+E_c(s),
\end{equation}
with $E_c$ holomorphic in $\operatorname{Re}s>\Theta$. Since $W(1)=W_+$, the poles at $s=1$ cancel. The right side is therefore meromorphic in $\operatorname{Re}s>\Theta$, with poles only at zeros $\rho$ of the $L_{ij}$, of residue $-W(\rho)c^*R(\rho)c$. By Lemma~\ref{lem:landau}, the abscissa of convergence $\sigma_c$ of the left side, if finite, is a singular point of the function it defines.

Suppose some $L_{ij}$ has a real zero in $(\Theta,1)$. As no zero lies near $s=1$, there is a largest one, $\beta^*$. Take $c=e_i$ if $R(\beta^*)_{ii}>0$, and otherwise $c=e_i+e_j$ with $R(\beta^*)_{ij}>0$; then $c^*R(\beta^*)c>0$. As $c$ and $R(\beta)$ have non-negative entries, the real poles of \eqref{eq:qrh-LF} in $(\Theta,\infty)$ are the real zeros $\beta\le\beta^*$ with $c^*R(\beta)c>0$, among them $\beta^*$. So $\sigma_c=\beta^*$. But as $s\searrow\beta^*$ along the reals, the left side of \eqref{eq:qrh-LF} is $\ge0$, while the right side is 
\[
\sim-W(\beta^*)\frac{c^*R(\beta^*)c}{s-\beta^*}\to-\infty.
\]
Hence there are no real zeros in $(\Theta,1)$.

Then \eqref{eq:qrh-LF} has no real singularity in $(\Theta,\infty)$ for any $c\in\mathcal C_0$, so $\sigma_c\le\Theta$ and $W(\rho)c^*R(\rho)c=0$ for every zero with $\operatorname{Re}\rho>\Theta$. Choosing $w=w_\varepsilon$ with $W_\varepsilon(\rho)\ne0$ and using the polarization fact above gives $R(\rho)=0$.
\end{proof}

Condition \eqref{eq:one-sided} says that $c^*G(Y)c\ge|c|^2(P_w(Y)-BY^{\Theta-\frac12})$ for every $c\in\C^m$. The proof uses (ii) only for $c\in\mathcal C_0$, and only for a family of weights whose transforms $W$ have no common zero, such as $\{w_\varepsilon\}$.

\subsection{A criterion for a single $L$-function satisfying the Ramanujan bound}\label{subsec:linear}
If $\pi$ satisfies the Ramanujan bound at all finite places (\S\ref{subsec:aut}), its coefficients satisfy $|\Lambda_\pi(m)|\le n\Lambda(m)$. Then positivity can be obtained by adding $n$ times the coefficients of $-\frac{\zeta'}\zeta$, instead of passing to Rankin--Selberg $L$-functions. Write $\psi_\pi(x)=\sum_{m\le x}\Lambda_\pi(m)$.

\begin{theorem}\label{prop:linear}
Let $\pi\ne\mathbf 1$ be unitary cuspidal on $\GL_n(\A)$, and let $\frac12\le\Theta<1$. Assume:
\begin{enumerate}[label=(\alph*)]
\item $|\Lambda_\pi(p^k)|\le n\log p$ for all $p$ and $k$; this follows from the Ramanujan bound $|\alpha_a(p)|=1$ at $p\nmid q(\pi)$ and $|\beta_a(p)|\le1$ at $p\mid q(\pi)$;
\item $\zeta(s)$ satisfies $\mathrm{QRH}(\Theta)$, i.e.\ $\psi(x)=x+O_\varepsilon(x^{\Theta+\varepsilon})$ for every $\varepsilon>0$.
\end{enumerate}
Then $L(s,\pi)$ satisfies $\mathrm{QRH}(\Theta)$ if and only if for every $\varepsilon>0$ there is $C_\varepsilon>0$ with
\[
\operatorname{Re}\psi_\pi(x)\ge-C_\varepsilon x^{\Theta+\varepsilon}\qquad(x\ge2).
\]
\end{theorem}
\begin{proof}
``Only if'' is the classical explicit formula. Conversely, since $\Lambda_{\pit}(m)=\overline{\Lambda_\pi(m)}$ (complex conjugate), assumption (a) shows that
\[
D(s)=-n\frac{\zeta'}{\zeta}(s)-\frac12\Bigl(\frac{L'}{L}(s,\pi)+\frac{L'}{L}(s,\pit)\Bigr)=\sum_m\bigl(n\Lambda(m)+\operatorname{Re}\Lambda_\pi(m)\bigr)m^{-s}
\]
has non-negative coefficients. Fix $\varepsilon$ and put 
\[
F(x)=n(\psi(x)-x)+\operatorname{Re}\psi_\pi(x)+Bx^{\Theta+\varepsilon},
\]
where, by (b) and the hypothesis on $\psi_\pi$, the constant $B$ can be chosen so that $F(x)\ge0$ for $x\ge x_0$, for some $x_0\ge2$. Its Mellin transform $\int_{x_0}^\infty F(x)x^{-s-1}dx$ equals $\frac{D(s)}s-\frac n{s-1}+\frac B{s-\Theta-\varepsilon}$ up to an entire function. The pole at $s=1$ cancels because $L(s,\pi)$ is entire and non-zero at $s=1$ (by (RS3) with $\pi'=\mathbf 1$). By $\mathrm{QRH}(\Theta)$ for $\zeta(s)$, in $\operatorname{Re}s>\Theta+\varepsilon$ the only possible poles are at zeros $\rho$ of $L(s,\pi)$ or $L(s,\pit)$. There the residue is $-\frac1{2\rho}\bigl(m_\pi(\rho)+m_{\pit}(\rho)\bigr)$, where $m_\pi(\rho)=\operatorname{ord}_\rho L(s,\pi)$ and $m_{\pit}(\rho)=m_\pi(\overline\rho)$, because $L(s,\pit)=\overline{L(\overline s,\pi)}$ (complex conjugate). Both orders are non-negative.

For a real zero $\beta$ the residue is $-\frac{m_\pi(\beta)}\beta<0$. Let $\beta^*$ be the largest real zero in $(\Theta+\varepsilon,1)$, if there is one. As in the proof of Theorem~\ref{thm:C}, the abscissa of convergence would be $\beta^*$, while the transform, which is $\ge0$ on the real axis to the right of the abscissa, tends to $-\infty$ as $s\searrow\beta^*$. Hence there are no real zeros in $(\Theta+\varepsilon,1)$. By Lemma~\ref{lem:landau} the transform is then holomorphic in $\operatorname{Re}s>\Theta+\varepsilon$. So $m_\pi(\rho)+m_\pi(\overline\rho)=0$ for every $\rho$ with $\operatorname{Re}\rho>\Theta+\varepsilon$, and since both terms are non-negative, $m_\pi(\rho)=0$. Thus $L(s,\pi)$ has no zero in $\operatorname{Re}s>\Theta+\varepsilon$. Since $\varepsilon>0$ was arbitrary, $L(s,\pi)$ has no zero in $\operatorname{Re}s>\Theta$, i.e.\ it satisfies $\mathrm{QRH}(\Theta)$.
\end{proof}

\subsection{Separating real zeros from non-real zeros}
\begin{proposition}\label{prop:split}
Assume Hypothesis~\ref{hyp:T}, and let $\frac12\le\Theta<1$.
\begin{enumerate}[label=(\alph*)]
\item $\Pi$ satisfies $\mathrm{QRH}(\Theta)$ if and only if both of the following hold: no $L_{ij}$ has a real zero in $(\Theta,1)$; and for every weight $w$,
\begin{equation}\label{eq:split}
\lmax(G(Y))\le P_w(Y)+O_w(Y^{\Theta-\frac12}).
\end{equation}
\item Let $c=(1,\dots,1)$. If for some weight $w$
\[
c^*G(Y)c\ge m\,P_w(Y)-BY^{\Theta-\frac12}\qquad\text{for all large }Y,
\]
then no $L_{ij}$ has a real zero in $(\Theta,1)$.
\end{enumerate}
\end{proposition}
\begin{proof}
(a) ``Only if'' follows from Proposition~\ref{prop:two-sided}. Conversely, assume the two conditions, fix $w$ and $c\in\mathcal C_0$, with $\mathcal C_0$ as in the proof of Theorem~\ref{thm:C}, and put 
\[
F^+_c(L)=|c|^2P_w(e^L)+B|c|^2e^{(\Theta-\frac12)L}-c^*G(e^L)c\ge0.
\]
As in \eqref{eq:qrh-LF}, its Laplace transform equals $-W(s)D_c(s)+\frac{|c|^2W_+e^{-(s-1)L_0}}{s-1}$ plus a function holomorphic in $\operatorname{Re}s>\Theta$. The poles at $s=1$ cancel, and the possible poles in $\operatorname{Re}s>\Theta$ are at zeros $\rho$, with residue $W(\rho)c^*R(\rho)c$. By the first condition $R(\beta)=0$ for real $\beta\in(\Theta,1)$, so the transform has no real singularity in $(\Theta,\infty)$. By Lemma~\ref{lem:landau} its abscissa of convergence is $\le\Theta$, hence $W(\rho)c^*R(\rho)c=0$ whenever $\operatorname{Re}\rho>\Theta$. Varying $w$ and $c$ gives $R(\rho)=0$, as in the proof of Theorem~\ref{thm:C}.

(b) This is the first step of the proof of Theorem~\ref{thm:C}, run with the single vector $c=(1,\dots,1)$. That step only used that $c$ has non-negative entries and $c^*R(\beta^*)c>0$, and for $c=(1,\dots,1)$, $c^*R(\beta^*)c=\sum_{i,j}R(\beta^*)_{ij}>0$ as soon as some $L_{ij}$ vanishes at $\beta^*$.
\end{proof}

A real zero very close to $s=1$ is called a \emph{Landau--Siegel zero}. Classical results exclude such zeros in many cases. Hoffstein--Ramakrishnan~\cite{HoffsteinRamakrishnan} showed that $L(s,\pi)$ has no Landau--Siegel zero for cusp forms $\pi$ on $\GL_2$. Goldfeld--Hoffstein--Lieman~\cite{GHL} did the same for $L(s,\Sym^2\pi)$ with $\pi$ non-dihedral, and Ramakrishnan--Wang~\cite{RamakrishnanWang} for most $L(s,\pi\times\pi')$ on $\GL_2\times\GL_2$. These exclude real zeros only in an interval $(1-\frac c{\log C},1)$. The first condition in Proposition~\ref{prop:split}(a) asks for an interval of fixed length.

\begin{problem}\label{prob:real}
Find $\delta>0$ and a natural infinite family of cuspidal $\pi$ of degree $\ge2$ (for instance all holomorphic newforms of weight $2$ and squarefree level) such that no $L(s,\pi)$ and no $L(s,\pi\times\pit)$ in the family has a real zero in $(1-\delta,1)$.
\end{problem}

By Proposition~\ref{prop:split}(b) this needs only lower bounds. For Dirichlet $L$-functions the analogous statement would exclude Landau--Siegel zeros in a strong form.
%%%%%%%% end s3.tex

%%%%%%%% begin s4.tex
%======================================================
\section{Alp{\"o}ge's approach and polynomial losses}\label{sec:dirichlet}

Alp{\"o}ge announced a proof of RH for $\zeta(s)$ and Dirichlet $L$-functions, released as a Lean formalization together with a four-page note~\cite{Alpoge}. The note names the main tools, among them theta lifts, Iwasawa theory and Bost's slope inequality, but contains no written proof, and the formalization has been checked by machine~\cite{LeanFRO}. We have not read the formalization. The description of its structure in the rest of this paragraph is taken from a third-party guide~\cite{riemannrev}, not from a primary source. According to~\cite{riemannrev}, a one-sided bound for a weighted prime sum on long windows of $Y$ excludes zeros, as in \S\ref{sec:criteria} (a ``localized'' Landau theorem); the bound comes from chains of theta lifts with a slope inequality, Galois representations and Iwasawa theory, and about $\sqrt x$ theta lifts balance its costs, which is where the square root, i.e.\ RH, comes from. Schematically, and in our own simplification rather than in the form of~\cite{riemannrev}, a parameter $m$ produces two error terms
\[
\frac xm+m,\qquad\text{balanced at }m\approx\sqrt x .
\]
In degree $\ge2$ each arithmetic ingredient would presumably need an analogue for $\pi$, which requires $\pi$ to be algebraic; Maass forms with eigenvalue $\ne\frac14$ are excluded. For QRH, a polynomial loss in this balance is harmless:

\begin{proposition}\label{prop:loss}
Let $A\ge1$ and $0\le\eta<1$, and put $\Theta=\frac{A+\eta}{A+1}$.
\begin{enumerate}[label=(\alph*)]
\item Let $\pi$ satisfy the assumptions of Theorem~\ref{prop:linear}, including $\mathrm{QRH}(\Theta)$ for $\zeta(s)$. Suppose there is a constant $C$ such that for all large $x$ and all integers $1\le m\le x$,
\[
\operatorname{Re}\psi_\pi(x)\ge-C\Bigl(\frac xm+m^Ax^\eta\Bigr).
\]
\noindent Then $L(s,\pi)$ satisfies $\mathrm{QRH}(\Theta)$.
\item Assume Hypothesis~\ref{hyp:T}. Suppose that for every $w\ge0$ there is a constant $C_w$ such that for all large $Y$ and all integers $1\le m\le Y$,
\[
\lmin\bigl(G(Y)\bigr)\ge P_w(Y)-C_w\Bigl(\frac{\sqrt Y}m+m^AY^{\eta-\frac12}\Bigr).
\]
\noindent Then $\Pi$ satisfies $\mathrm{QRH}(\Theta)$.
\end{enumerate}
\end{proposition}
\begin{proof}
(a) Take $m=\lceil x^{(1-\eta)/(A+1)}\rceil$. Then $\frac xm\le x^{\Theta}$ and $m^Ax^\eta\ll x^{A(1-\eta)/(A+1)+\eta}=x^\Theta$, so $\operatorname{Re}\psi_\pi(x)\ge-C'x^\Theta$ for some $C'$, and Theorem~\ref{prop:linear} applies. (b) The same choice with $x=Y$ gives $\lmin(G(Y))\ge P_w(Y)-O_w(Y^{\Theta-\frac12})$, and Theorem~\ref{thm:C} applies.
\end{proof}

The case $A=1$, $\eta=0$ is the balance $\frac xm+m$ above, with $\Theta=\frac12$.
%%%%%%%% end s4.tex

%%%%%%%% begin s4b.tex
%======================================================
\section{The cubic-theta method for Dirichlet $L$-functions and its extension to $\GL(2)$}\label{sec:cubic}

In October 2026 OpenAI released manuscripts claiming $L(s,\eta)\ne0$ for $\operatorname{Re}s>\frac78$ (and $\frac{11}{12}$) for every finite-order Hecke character $\eta$ of $F=\Q(\sqrt{-3})$, hence for $\zeta(s)$ and all Dirichlet $L$-functions~\cite{OpenAI78,OpenAI1112}. For variants see \S\ref{sec:intro}. We follow the shorter argument of Kintali~\cite{Kintali}, which gives $\frac{47}{48}$.

\subsection{Cubic Gauss sums, the cubic theta function and the large sieve}\label{subsec:gauss}
Let $\omega=e^{\frac{2\pi i}3}$, $\mathcal O=\mathbb Z[\omega]$, and call $c\in\mathcal O$ \emph{primary} if $c\equiv1\bmod3$. For primary $c$ let $(\frac{\cdot}{c})_3$ be the cubic residue symbol and
\[
g(c)=\sum_{d\bmod c}\Bigl(\frac dc\Bigr)_3e\Bigl(\operatorname{tr}\frac d{c\sqrt{-3}}\Bigr),\qquad e(x)=e^{2\pi ix}.
\]
The facts we need are:
\begin{gather}
|g(c)|=\mathrm N(c)^{\frac12}\ \ (c\text{ squarefree}),\qquad g(c_1c_2)=\overline{\Bigl(\frac{c_1}{c_2}\Bigr)_3}\,g(c_1)g(c_2)\ \ ((c_1,c_2)=1),\label{eq:gauss}\\
\sum_{c\text{ primary}}\frac{g(c)}{\mathrm N(c)^{s}}\ \text{ is meromorphic on }\C,\ \text{with only pole in }\operatorname{Re}s>1\text{ at }s=\tfrac43\notag
\end{gather}
(Kubota, Patterson).
The second line holds because there is an automorphic form $\theta$ on the threefold metaplectic cover of $\GL_2$ over $F$, the \emph{cubic theta function}, whose Fourier coefficients are essentially $g(c)$. Write $\gamma_2(c)=\mathrm N(c)^{-1/2}g(c)$ for the normalized Gauss sum, so $|\gamma_2(c)|=1$ for squarefree $c$ prime to $3$; up to normalization these are the Fourier coefficients of $\theta$~\cite[App.~B]{Kintali}. The automorphy of $\theta$ gives a summation formula (``reflection'') of the form
\begin{equation}\label{eq:reflection}
\sum_c\gamma_2(c)\phi(c)=\sum_c\gamma_2^\dagger(c)\,\widehat\phi^\dagger(c),
\end{equation}
where $\gamma_2^\dagger$ are the coefficients of $\theta$ at another cusp and $\widehat\phi^\dagger$ is an integral transform of $\phi$; roughly, a sum of length $X$ becomes one of length about $\frac{\text{level}}X$. The explicit form we rely on is that of Dunn and Radziwi\l\l~\cite{DunnRadziwill}.

\emph{Large sieve.} For coefficients $a_c$ supported on squarefree $c$ with $\mathrm N(c)\le C$,
\begin{align}
\sum_{\substack{\mathrm N(m)\le M\\ m\text{ squarefree}}}\Bigl|\sum_ca_c\Bigl(\frac mc\Bigr)_2\Bigr|^2&\ll_\varepsilon(MC)^\varepsilon(M+C)\sum_c|a_c|^2 &&\text{(quadratic~\cite{HeathBrownQuadratic,GoldmakherLouvel})},\label{eq:ls2}\\
\sum_{\substack{\mathrm N(m)\le M\\ m\text{ squarefree}}}\Bigl|\sum_ca_c\Bigl(\frac mc\Bigr)_3\Bigr|^2&\ll_\varepsilon(MC)^\varepsilon\bigl(M+C+(MC)^{\frac23}\bigr)\sum_c|a_c|^2 &&\text{(cubic~\cite{HeathBrownCubic})}.\label{eq:ls3}
\end{align}
The term $(MC)^{\frac23}$ in \eqref{eq:ls3} is the obstacle that the method has to avoid.

\emph{Kummer characters.} For $u\in\mathcal O$ let $\psi_u$ be the finite-order Hecke character $c\mapsto(\frac uc)$ given by a power residue symbol. Let $\mathcal P_F$ be the set of primitive finite-order Hecke characters of $F$; it is closed under $\eta\mapsto\eta\psi_u$.

\subsection{Outline of the argument for finite-order Hecke characters of $\Q(\sqrt{-3})$}\label{subsec:outline}
Put
\[
\beta^*=\sup\{\operatorname{Re}\rho:\ \rho\ \text{a non-trivial zero of}\ L(s,\eta),\ \eta\in\mathcal P_F\},
\]
and suppose $\beta^*>b$, where $b=\frac{47}{48}$ in~\cite{Kintali}. Fix $\eta\in\mathcal P_F$ and a finite set $S$ of excluded primes (those above $6$, the conductor primes of $\eta$, and all primes of norm $\le P_0$), and write $L^S_F$ for $L$-functions with the Euler factors at $S$ removed. One compares two evaluations of a normalized smoothed sum $J_\eta(Z)$.
\begin{enumerate}[label=(\arabic*)]
\item \emph{An auxiliary sum.} $J_\eta(Z)$ (called the probe in~\cite{Kintali}) is a smoothed sum, at the balanced scales $X=Y=Z^{\frac12}$, over $m\in\mathcal O$ and ideals $s$ with $\mathrm N(s)\asymp Y$, built from $\eta$, residue symbols, sextic Gauss sums $g_{\chi_s}(s,-m)$ and $\gamma_2(c)$ \cite[(2), (7)]{Kintali}.
\item \emph{Analytic side.} Poisson summation over $m\in\mathcal O$ writes $J_\eta(Z)$ as a Mellin integral of
\[
\sum_u(\cdots)\,\frac{\zeta^S_F(6z)\,L^S_F(w,\psi_u)}{L^S_F(x,\eta\psi_u)}\,H_{\eta,u}(x,w,z),
\]
where $u$ runs over sixth-power-free elements prime to $S$ and $H_{\eta,u}$ is an Euler product \cite[(5), (6)]{Kintali}. The row $u=1$ gives the main term \cite[(10)]{Kintali}
\[
f_\eta(Z)=\frac1{2\pi i}\int_{(2)}e^{(s-\frac56)^2}\,\frac{H_\eta(s)}{L^S_F(s,\eta)}\,Z^{s-\frac23}ds,
\]
where $H_\eta$ is holomorphic on $\operatorname{Re}s>\frac{11}{12}$ with $|H_\eta(s)-1|\le\frac12$ there \cite[(9)]{Kintali}. For the nonunit rows with $\mathrm N(u)\asymp U=Z^d$, three inputs are used: the functional equation of the \emph{numerator} $L(w,\psi_u)$, which costs $U^{a-\frac12}$ on the reflected line \cite[Lemma~6]{Kintali}; bounds $1/L(x,\eta\psi_u)\ll_\varepsilon(\text{conductor})^\varepsilon$ to the right of the zeros \cite[Lemma~5]{Kintali}; and a zero-density estimate, which shows that the number of rows whose denominator has a zero of real part $\ge a$ is $\ll_\varepsilon U^{R(a)+\varepsilon}$, where \cite[(16)]{Kintali}
\[
R(a)=\min\{1,\,5(1-a)\}.
\]
These rows contribute $\ll Z^{\beta^*-\frac23+E(d,a)}$ with
\begin{equation}\label{eq:Eda}
E(d,a)=\frac a2-\beta^*+\frac{13}{150}+d\bigl(R(a)+a-\tfrac{21}{25}\bigr).
\end{equation}
At $d=\frac12$ this is $a+\frac{R(a)}2-\frac13-\beta^*$, and $\max_a\bigl(a+\frac{R(a)}2-\frac13\bigr)=\frac{29}{30}$. With margins for the range of $d$ and for losses, this gives \cite[Lemma~7]{Kintali}
\begin{equation}\label{eq:analytic-side}
J_\eta(Z)-f_\eta(Z)\ll Z^{\beta^*-\frac23-\delta_0}\qquad\text{if }\beta^*>\tfrac{47}{48},\qquad\delta_0=\tfrac1{4800}\ \text{independent of }\eta.
\end{equation}
\item \emph{Arithmetic side.} With $\alpha(a)=a/|a|$ and $\nu$ a fixed finite ray character supported on $S$, $J_\eta(Z)$ is built from the sums \cite[(3)]{Kintali}
\begin{equation}\label{eq:rows}
B_m(Z)=\sum_{c\text{ squarefree},\ b\text{ primary}}\frac{\gamma_2(c)\,\overline{\alpha(cb^3)}\,\nu(cb^3)\,\chi_{cb^3}(m)}{\mathrm N(c)^{\frac12}\,\mathrm N(b)}\,V\Bigl(\frac{\mathrm N(c)\mathrm N(b)^3}Z\Bigr),
\end{equation}
$\chi_{cb^3}(m)$ a sextic residue symbol and $V$ a smooth cut-off. Applying \eqref{eq:reflection} to each row and then \eqref{eq:ls2} gives a mean-square bound for these sums \cite[Lemma~4]{Kintali}; together with a bound $\ll Z^{\frac12}$ for the squared norm of the remaining additive factor \cite[(14)]{Kintali} and Cauchy--Schwarz in $m$,
\begin{equation}\label{eq:row-energy}
\sum_{0<\mathrm N(m)\le Z}|B_m(Z)|^2\ll_\varepsilon Z^{E+\varepsilon}\quad\text{with }E=1,\qquad\text{hence}\qquad J_\eta(Z)\ll_\varepsilon Z^{\frac E2-\frac14+\varepsilon}.
\end{equation}
No information on zeros is used.
\item \emph{Conclusion.} If $\frac E2-\frac14<\beta^*-\frac23-\delta_0$, then \eqref{eq:analytic-side} and \eqref{eq:row-energy} give $f_\eta(Z)\ll Z^{\beta^*-\frac23-\delta_0}$. The Mellin transform 
\[
\int_0^\infty f_\eta(Z)Z^{-s+\frac23}\frac{dZ}Z
\]
equals $e^{(s-\frac56)^2}H_\eta(s)/L^S_F(s,\eta)$, so it is holomorphic in $\operatorname{Re}s>\beta^*-\delta_0$. Since $\beta^*-\delta_0>\frac{11}{12}$, one may divide by $H_\eta$, and $L^S_F(s,\eta)\ne0$ for $\operatorname{Re}s>\beta^*-\delta_0$, for every $\eta\in\mathcal P_F$. This contradicts the definition of $\beta^*$. Finally 
\[
L(s,\chi\circ\mathrm N_{F/\Q})=L(s,\chi)L(s,\chi\chi_{-3})
\]
transfers the result to $\Q$; the identity holds up to finitely many Euler factors at primes dividing $3q(\chi)$, which have no zeros in $\operatorname{Re}s>0$~\cite[(25)]{Kintali}.
\end{enumerate}

The argument therefore needs three conditions:
\begin{equation}\label{eq:three-conditions}
\begin{aligned}
&\beta^*>\tfrac{47}{48}&&\text{(comparison)},\\
&\beta^*>\tfrac E2+\tfrac5{12}+\delta_0&&\text{(mean square)},\\
&\beta^*-\delta_0>\tfrac{11}{12}&&\text{(division by }H_\eta).
\end{aligned}
\end{equation}
With $E=1$ the first one determines the result $\frac{47}{48}$; the second and third only require $\beta^*>\frac{11}{12}+\delta_0$.

The mean-square condition tolerates losses, as in Proposition~\ref{prop:loss}: it holds for $\beta^*$ near $1$ as soon as $E<\frac76$. Without the reflection one would need a large sieve for the residue symbols themselves; for cubic symbols, \eqref{eq:ls3} with $M=C=Z$ gives only $E=\frac43$, which is too large.

\subsection{Which steps carry over to cuspidal representations of $\GL(2)$}\label{subsec:cubic-gl2}
Let $\pi$ be unitary cuspidal on $\GL_2(\A_\Q)$, holomorphic or Maass, $\chi_{-3}$ the quadratic character of $F/\Q$, and $\pi_F$ the base change (Langlands):
\begin{gather*}
L(s,\pi_F)=L(s,\pi)L(s,\pi\otimes\chi_{-3}),\\
\lambda_{\pi_F}(\mathfrak p)=\lambda_\pi(p)\ \ (p=\mathfrak p\overline{\mathfrak p}\text{ split}),\qquad\lambda_{\pi_F}(p)=\lambda_\pi(p)^2-2\omega_\pi(p)\ \ (p\text{ inert}),
\end{gather*}
for $p\nmid 3q(\pi)$, where $\omega_\pi$ is the central character. Assume $\pi\not\cong\pi\otimes\chi_{-3}$; then $\pi_F$ is cuspidal~\cite{LanglandsBC}. Replace $\mathcal P_F$ by $\{\pi_F\otimes\eta:\eta\in\mathcal P_F\}$ and $\beta^*$ by the corresponding $\beta^*_\pi$.

\emph{Steps (1) and (4)} carry over formally: the family is closed under $\eta\mapsto\eta\psi_u$, and $L(s,\pi_F)$ transfers back to $\Q$. Step (4) also needs the Euler product that replaces $H_\eta$ to be holomorphic and non-vanishing in the half-plane where one divides by it; this depends on the local computation in step (2).

\emph{Step (2).} We expect the Poisson step to produce, as for $\GL_1$, the numerator $L(w,\psi_u)$, a $\GL_1$ function whose functional equation costs $U^{a-\frac12}$ as before, and the denominator $L(x,\pi_F\otimes\eta\psi_u)$; the local factors $H_{\eta,u}$ change, since $\lambda_{\pi_F}$ is not completely multiplicative. The denominator is used only to the right of $\beta^*_\pi$, where the Borel--Carath\'eodory lemma bounds it as for $\GL_1$. The Ramanujan bound for $\pi_F$ is used only for the convergence of local factors near $\operatorname{Re}s=1$; for Maass forms, where it is not known, we expect the Kim--Sarnak bound $|\alpha_a(p)|\le p^{\frac7{64}}$ to suffice for this purpose.

The essential change is in the count of rows. The conductor of $\pi_F\otimes\psi_u$ is $\ll U^2$, compared with $\ll U$ for $\psi_u$. Suppose that a zero-density estimate for the family $\{\pi_F\otimes\psi\}$ shows, as in~\cite[(16)]{Kintali}, that the number of rows whose denominator has a zero of real part $\ge a$ is $\ll_\varepsilon U^{R(a)+\varepsilon}$, where $R(a)=\min\{1,c(1-a)\}$ in \eqref{eq:Eda}. With the other parameters of~\cite{Kintali} unchanged, the comparison \eqref{eq:analytic-side} at $d=\frac12$ requires $\max_a\bigl(a+\frac{R(a)}2-\frac13\bigr)<1$. For $c>2$ the maximum is $\frac76-\frac1c$, attained at $a=1-\frac1c$, so the condition is
\[
c<6 .
\]
For $\GL_1$ one has $c=5$~\cite[(16)]{Kintali}. A density hypothesis for the family $\{\pi_F\otimes\psi:\mathrm N\mathfrak f(\psi)\le U\}$, which has about $U^2$ members, in the form $\sum N(\sigma,T,\pi_F\otimes\psi)\ll_\varepsilon(U^2T)^{2(1-\sigma)+\varepsilon}$, would give $c=4$. We have not found a zero-density estimate for this family with $c<6$, and we have not determined the value of $c$ given by adapting the $\GL_1$ argument, in which the larger conductor enters through the lengths of the zero-detecting polynomials. Whether such an estimate, or a different choice of the scales $X,Y$, of the contour $\operatorname{Re}z=z_0$ and of the cutoff for large rows, makes the comparison work is open.

\emph{Step (3)} does not carry over. For $\GL_1$, $\eta$ is periodic and is absorbed into finitely many additive twists in \eqref{eq:reflection}. The eigenvalues $\lambda_{\pi_F}(c)$ are not periodic, and we expect the rows to take the form
\begin{equation}\label{eq:rows-gl2}
B^\pi_m(Z)=\sum_c\gamma_2(c)\lambda_{\pi_F}(c)\chi_c(m)\,\mathrm N(c)^{-\frac12}V\bigl(\mathrm N(c)/Z\bigr)
\end{equation}
(we suppress the factors $\overline{\alpha(cb^3)}\nu(cb^3)$ and the cube part $b$ of \eqref{eq:rows}, which do not affect the large sieve), to which \eqref{eq:reflection} does not apply. We have not derived \eqref{eq:rows-gl2} from a $\GL_2$ version of step (2); only its shape matters below.

\begin{problem}\label{prob:cubic-gl2}
Let $\pi_F$ be cuspidal on $\GL_2$ over $F=\Q(\sqrt{-3})$. Prove
\[
\sum_{0<\mathrm N(m)\le Z}|B^\pi_m(Z)|^2\ll Z^{E}
\]
with $E<\frac76$, the mean-square condition in \eqref{eq:three-conditions}.
\end{problem}

Here $E<\frac76$ is the condition under which the mean-square condition in \eqref{eq:three-conditions} holds for some $\beta^*<1$, with the normalization of~\cite{Kintali}. It is a threshold of this argument, not a necessary condition for QRH, and it is not sufficient by itself, since step (2) must also hold. Problem~\ref{prob:cubic-gl2} concerns step (3) only; for $\GL_2$ the comparison in step (2) is a second, independent obstacle. Numerical data for one $\GL_2$ form, consistent with $E=1$ up to logarithms, are given in Appendix~\ref{app:rowenergy}. Nothing in Problem~\ref{prob:cubic-gl2} distinguishes holomorphic from Maass forms. A possible approach is discussed in \S\ref{subsec:strategy}.
%%%%%%%% end s4b.tex

%%%%%%%% begin s5.tex
%======================================================
\section{Analytic problems related to the criteria of Section~\ref{sec:criteria}}\label{sec:directions}

\subsection{Criteria that use only a finite range of $Y$}
Theorems~\ref{thm:C} and~\ref{prop:linear} use all large $Y$ with a fixed constant. Arithmetic inputs, such as that described in \S\ref{sec:dirichlet}, may be uniform only for $Y$ in long but finite ranges, such as $[Y_1,Y_1^{\frac32}]$.

\begin{problem}\label{prob:qrh-local}
Find $\Theta'=\Theta'(\Theta,B)<1$ and $T(Y_1)\to\infty$ such that
\[
\lmin(\Gt(Y))\ge1-BY^{\Theta-1}\ \ (Y_1\le Y\le Y_1^{\frac32})\ \Longrightarrow\ L_{ij}(\rho)\ne0\ \text{ for }\operatorname{Re}\rho>\Theta',\ |\operatorname{Im}\rho|\le T(Y_1).
\]
\end{problem}

The natural tool is Tur{\'a}n's power-sum method, i.e.\ lower bounds for $\max_{N\le\nu\le2N}|\sum_jb_jz_j^\nu|$, as used by Pintz to detect single zeros from prime sums over finite ranges. Zero-density estimates for Rankin--Selberg families~\cite{DensityGLn} show that, for some constant $A$, all but $|\mathcal F|^{A(1-\Theta)+\varepsilon}$ members of a family $\mathcal F$ satisfy $\mathrm{QRH}(\Theta)$ up to a fixed height; in terms of Theorem~\ref{thm:C}, they give the lower bound on average.

\subsection{Positivity on the zero side: Weil's criterion for families}\label{subsec:positivity}
Weil's criterion~\cite{Weil52,Weil72,BombieriLagarias} states that GRH for a single $L$-function is equivalent to $\sum_\gamma h(\gamma)\ge0$ for all $g=f*f^-$, where $f\in C_c^\infty(\R)$ is real, $f^-(x)=f(-x)$ and $h=|\hat f|^2$. For a family, $Z(h)$ need not be positive semi-definite: for $\Pi=(\mathbf 1,\chi)$ with $\chi$ primitive mod $q$ and $c=(1,-1)$ one has $c^*Z(h)c=-2g(0)\log q+O_h(1)$, also for $\operatorname{supp}g\subset(-\log2,\log2)$, where Connes--Consani~\cite{ConnesConsani} prove archimedean positivity for a single $L$-function.

\begin{problem}\label{prob:positivity}
Find a normalization $D(h)$, built from conductors and gamma factors, with $\text{GRH for }\Pi\iff Z(h)-D(h)\succeq0$ for all $g=f*f^-$.
\end{problem}

%======================================================
\section{Possible extensions}\label{sec:targets}

\subsection{$L$-functions of degree one: Hecke characters and Artin $L$-functions}\label{subsec:deg1}
\begin{enumerate}[label=(\roman*),itemsep=2pt]
\item \emph{Finite-order Hecke characters over any number field.} Cureton--Thorner~\cite{CuretonThorner} claim $\zeta_K(s)\ne0$ for $\operatorname{Re}s>\frac{31}{32}$, $s\ne1$, for every number field $K$, hence the same for every finite-order Hecke $L$-function over $K$, where holomorphic; Liu~\cite{Liu2} claims $0.874886\ldots$ for the latter (\S\ref{sec:cubic}).
\item \emph{Artin $L$-functions.} By Brauer's induction theorem, for a representation $\rho$ of $\mathrm{Gal}(K/\Q)$,
\[
\chi_\rho=\sum_jn_j\operatorname{Ind}_{H_j}^{G}\eta_j\ (n_j\in\mathbb Z,\ \eta_j\text{ one-dimensional})\ \Longrightarrow\ L(s,\rho)=\prod_jL(s,\eta_j)^{n_j},
\]
with $L(s,\eta_j)$ finite-order Hecke $L$-functions over $K^{H_j}$. By (i), $L(s,\rho)\ne0$ for $\operatorname{Re}s>\frac{31}{32}$, without the Artin conjecture. This includes weight-one newforms and Maass forms of Galois type.
\item \emph{Hecke characters of infinite order.} These are not covered by (i). Over $F=\Q(\sqrt{-3})$, Rubinstein and Restrepo Borrero~\cite{RRB} claim, by adapting~\cite{OpenAI1112,OpenAI78}, that $L(s,\eta)\ne0$ for $\operatorname{Re}s>\frac78$ for every Hecke character $\eta$ of infinity type $\pm1$. For other infinity types we expect the method of \S\ref{sec:cubic} to apply, for the reasons given below.
\end{enumerate}

\paragraph{Hecke characters of infinite order.}
Every ideal of $\mathcal O$ prime to $3$ has a unique primary generator $\gamma$, and a Hecke character of $F$ is, up to $|\cdot|^{it}$,
\[
\eta\bigl((\gamma)\bigr)=\chi(\gamma)\Bigl(\frac\gamma{|\gamma|}\Bigr)^{\ell},\qquad\chi\text{ a character of }(\mathcal O/\mathfrak f)^\times,\ \ \ell\in\mathbb Z\ (\text{infinity type}).
\]
It has infinite order iff $\ell\ne0$. In the construction of \S\ref{sec:cubic}, as in~\cite{Kintali}, the rows already contain the factor $\overline{\alpha(A)}$ in front of $\eta(A)$, $A=cb^3$, so for the family $\{\eta\psi:\psi\in\mathcal P_F\}$ they contain
\[
\overline{\alpha(A)}\,\eta(A)=\chi(A)\,\overline{\alpha(A)}^{\,j},\qquad j=1-\ell ,
\]
with $\chi$ periodic. The steps are affected as follows.
\begin{itemize}
\item \emph{Steps (1)--(2).} The Poisson summation is in the element variable $m$, with a radial weight; $\eta$ enters only through the completed index $A$. In the local factors of~\cite[App.~A]{Kintali}, $\eta$ occurs only through its values at primes, which have absolute value one. We expect these steps to be unchanged.
\item \emph{Zero density.} Large sieve inequalities are unchanged when all coefficients are multiplied by the fixed unimodular $\eta$. The Hecke zero-density estimate used in~\cite[\S4.1]{Kintali} is restricted there to angular type zero; according to~\cite{Kintali}, the published estimate also covers non-zero angular types. The conductor of $\eta\psi$ grows polynomially in $|\ell|$.
\item \emph{Step (3).} In~\cite[App.~B]{Kintali} the reflection is obtained from the derivative $\partial_{\bar z}$ of the cubic theta function at $z=0$; this derivative produces the factor $\overline{\alpha(A)}$ and removes the constant terms at the other cusps. For $j\ge1$ one may use $\partial_{\bar z}^{\,j}$ instead; for $j=2$ this is the approach of~\cite{RRB}, which also indicates the general case. At the cusp $a/c$ the coordinate $z'$ of the transformed point is $-\delta/c-\bar z/(c^2(|z|^2+v^2))$, and every monomial in the expansions of $\bar z'$ and $v'$ contains $z$; hence
\[
\partial_{\bar z}^{\,j}\,\overline{\theta}(a/c+z,v)\big|_{z=0}=\overline{\kappa(k_g)}\Bigl(-\frac1{c^2v^2}\Bigr)^{j}\,\partial_{z'}^{\,j}\,\overline{\theta}\bigl(H(z',\tfrac1{q_cv})\bigr)\Big|_{z'=-\delta/c}.
\]
The same Mellin argument then gives a reflection of the form~\eqref{eq:reflection} in which the dual coefficients acquire $\alpha(\mu)^j$, the scalar acquires $\overline{\alpha(c)}^{\,2j}$, and the gamma quotient becomes
\[
\prod_\pm\frac{\Gamma\bigl(\frac{j+1}2+t\pm\frac16\bigr)}{\Gamma\bigl(\frac{j+1}2-t\pm\frac16\bigr)}
\]
($j=1$ is the case of~\cite{Kintali}). For $j\le-1$ one uses $\partial_z^{\,|j|}$. For $j=0$, i.e.\ $\ell=1$, the constant terms survive; since $L(s,\bar\eta)=\overline{L(\bar s,\eta)}$, one may replace $\eta$ by $\bar\eta$, for which $j=2$. Ji works with the analogous quartic Kubota series~\cite{Ji}.
\end{itemize}

\emph{Expectation.} $\mathrm{QRH}(\Theta)$ holds for $L(s,\eta)$ for every Hecke character $\eta$ of $\Q(\sqrt{-3})$, possibly with $\Theta$ independent of $\eta$; for infinity type $\pm1$ this is the claim of~\cite{RRB}. For general infinity type the following points have not been verified here: (a) the details of the reflection with $\partial_{\bar z}^{\,j}$, including the bounds for the transformed test function; (b) the functional equations with gamma factor $\Gamma(s+\frac{|\ell|}2)$ in the zero-free disk argument~\cite[Lemmas~5, 6]{Kintali}, and the zero-density estimate for a fixed non-zero angular type; (c) uniformity in $\ell$, which is not needed for a single $\eta$.

\subsection{Cuspidal representations of $\GL(2)$}\label{subsec:gl2-expect}
Assume $\pi\not\cong\pi\otimes\chi_{-3}$, as in \S\ref{subsec:cubic-gl2}.

\emph{Expectation.} Steps (1) and (4) of \S\ref{sec:cubic} carry over to $\{\pi_F\otimes\eta\}$ (\S\ref{subsec:cubic-gl2}). If, in addition, the comparison estimate \eqref{eq:analytic-side} holds for this family with some $\delta_0>0$, then
\[
\text{Problem~\ref{prob:cubic-gl2} with }E<\tfrac76\ \Longrightarrow\ L(s,\pi)L(s,\pi\otimes\chi_{-3})\ne0\ \text{ for }\operatorname{Re}s>\Theta_\pi,\ \text{some }\Theta_\pi<1,
\]
for holomorphic and Maass forms alike.

This is not a theorem: the comparison estimate is open (\S\ref{subsec:cubic-gl2}). The phase cancellations of~\cite[App.~A]{Kintali} with $\eta(A)$ replaced by Hecke eigenvalues have also not been verified.

\subsection{Remarks on Problem~\ref{prob:cubic-gl2}}\label{subsec:strategy}
Write $\lambda=\lambda_{\pi_F}$ and 
\[
a_c=\gamma_2(c)\lambda(c)\mathrm N(c)^{-\frac12}V\Bigl(\frac{\mathrm N(c)}Z\Bigr),
\]
so that $B^\pi_m(Z)=\sum_ca_c\chi_c(m)$. By Rankin--Selberg theory,
\begin{equation}\label{eq:RS-mean}
\sum_{\mathrm N(c)\le x}|\lambda(c)|^2\sim c_\pi x,\qquad\text{so}\qquad\sum_c|a_c|^2\ll\log Z .
\end{equation}

\emph{(a) The comparison step.} Problem~\ref{prob:cubic-gl2} is necessary but not sufficient: the comparison \eqref{eq:analytic-side} must also hold for $\{\pi_F\otimes\eta\}$, and with the parameters of~\cite{Kintali} this needs $c<6$ (\S\ref{subsec:cubic-gl2}). Re-optimizing the scales $X,Y$, the contour $z_0$ and the cutoff for large rows, with $R(a)$ for twists of a $\GL_2$ form, is a finite computation along~\cite[\S4]{Kintali}, and it decides whether step (2) can work at all.

\emph{(b) A reflection formula for each row.} By cubic reciprocity, $\chi_c(m)$ is, up to bounded factors, a character $\chi_m(c)$ of conductor $\ll\mathrm N(m)$. So each row is a smoothed partial sum of
\[
D_m(s)=\sum_c\gamma_2(c)\lambda(c)\chi_m(c)\,\mathrm N(c)^{-s}.
\]
This is a Rankin--Selberg convolution. Formally, with $\varphi_m$ a newform in $\pi_F\otimes\chi_m$ and $E^{(3)}(g,s)$ an Eisenstein series on the threefold cover of the same level,
\begin{equation}\label{eq:unfold}
\int_{\Gamma_m\backslash\mathbb H^3}\varphi_m(g)\,\overline{\theta(g)}\,E^{(3)}(g,s)\,dg=\Gamma_\infty(s)\sum_c\frac{\lambda(c)\chi_m(c)\overline{\gamma_2(c)}}{\mathrm N(c)^{s}},
\end{equation}
where $\mathbb H^3$ is hyperbolic $3$-space and $\Gamma_\infty(s)$ an archimedean factor. (This is the coefficient sequence of $D_m$ up to complex conjugation of $\gamma_2$, which is harmless.) The functional equation of $E^{(3)}$ in $s$ gives one for the left side, and Mellin inversion turns it into a Voronoi-type formula
\begin{equation}\label{eq:voronoi}
B^\pi_m(Z)=\varepsilon_m\Bigl(\frac{Z_m^*}{Z}\Bigr)^{\kappa}\sum_cb_m(c)\,\mathrm N(c)^{-\frac12}V^*\bigl(\mathrm N(c)/Z^*_m\bigr)+(\text{polar terms}),\qquad Z^*_m\asymp\frac{\mathrm N(m)^{A}}{Z},
\end{equation}
with $|\varepsilon_m|=1$, some $\kappa$ and $A$, and dual coefficients $b_m(c)$. The required properties are: (i) $A$ small, so that the dual sum is short for $\mathrm N(m)\le Z$; (ii) all constants polynomial in $\mathrm N(m)$; (iii) 
\[
b_m(c)=\overline{\gamma^\dagger_2(c)}\lambda^\dagger(c)\xi_c(m)
\]
with $\xi_c$ a \emph{quadratic} symbol. Precedents: Bump--Ginzburg--Hoffstein use $\theta$ in an integral representation of the symmetric cube $L$-function~\cite{BGH}, and the double Dirichlet series of Brubaker--Friedberg--Hoffstein~\cite{BFH},
\[
Z(s,w)=\sum_{c,m}\frac{\lambda(m)\,g(c)\,\bigl(\frac mc\bigr)_3}{\mathrm N(m)^s\mathrm N(c)^w}\quad(\text{roughly}),
\]
have a group of functional equations in $(s,w)$. Our $D_m$ corresponds to fixing $m$ and summing over $c$ with $\lambda(c)$ in place of $\lambda(m)$, which is a different arrangement. We have not checked whether the $(s,w)$-functional equations of~\cite{BFH} give \eqref{eq:voronoi} with properties (i)--(iii).

\emph{(c) Averaging after the reflection.} Assume \eqref{eq:voronoi} with (i)--(iii). The dual coefficients satisfy $|b_m(c)|\le|\lambda^\dagger(c)|$, so by \eqref{eq:RS-mean} $\sum_c|b_m(c)|^2\mathrm N(c)^{-1}|V^*|^2\ll\log Z$. For $\mathrm N(m)\asymp M$ we have $Z^*\asymp\frac{M^A}Z$, and the quadratic large sieve \eqref{eq:ls2} gives
\[
\sum_{\mathrm N(m)\asymp M}|B^\pi_m(Z)|^2\ll_\varepsilon\Bigl(\frac{Z^*}Z\Bigr)^{2\kappa}(MZ^*)^\varepsilon(M+Z^*)\log Z .
\]
If $A\le2$ and $\kappa\ge0$, then $Z^*\le Z$ for $M\le Z$, the right side is $\ll_\varepsilon Z^{1+\varepsilon}$, and summing over dyadic $M\le Z$ gives $E=1+\varepsilon$. Thus, given \eqref{eq:voronoi} with (i)--(iii), $A\le2$ and $\kappa\ge0$, the eigenvalues enter only through their mean square \eqref{eq:RS-mean}, and Problem~\ref{prob:cubic-gl2} reduces to (b).

\subsection{Higher rank and holomorphic forms}
For $n\ge3$: on Alp{\"o}ge's route Galois representations exist for regular algebraic $\pi$ over CM fields~\cite{HLTT,Scholze}, but the Ramanujan bound is in general not known, so only Theorem~\ref{thm:C} applies; on the cubic-theta route, step (3) would need cubic Gauss sums twisted by $\GL_n$ coefficients.

For holomorphic $f$, Alp{\"o}ge's route gives a second formulation of the $\GL_2$ problem, needing an analogue of the arithmetic bound of \S\ref{sec:dirichlet} for $f$ and Iwasawa theory for the Galois representation $\rho_f$ (Greenberg's $\mu=0$ conjecture for Selmer groups~\cite{Greenberg}). By Theorem~\ref{prop:linear} it reduces to the following.

\begin{problem}\label{prob:qrh-gl2}
Let $f$ be a holomorphic newform with trivial character (e.g.\ $\Delta$), and assume RH for $\zeta(s)$. Prove that for some $\delta>0$ and $C$
\[
\sum_{p\le x}\lambda_f(p)\log p\ \ge\ -C\,x^{1-\delta}\qquad(x\ge2).
\]
\end{problem}

By Theorem~\ref{prop:linear} this is equivalent to $\mathrm{QRH}(1-\delta)$ for $L(s,f)$.
%%%%%%%% end s5.tex

%%%%%%%% begin s6.tex
%======================================================
\section{Consequences of QRH: telling representations apart by small primes}\label{sec:consequences}

Conversely to \S\ref{sec:criteria}, a zero-free half-plane bounds the prime side uniformly in $m$ and $Q$. The application: given $\pi\not\cong\pi'$, how small can $p$ with $A_p(\pi)\ne A_p(\pi')$ be taken?

\begin{definition}\label{def:X}
$X(\Pi)$ is the least $X$ such that the vectors $v_{p,k}$ with $p\nmid N$ and $p^k\le X$ span $\C^m$, i.e.\ such that the functions $p^k\mapsto\tr A_p(\pi_i)^k$, $1\le i\le m$, are linearly independent on unramified prime powers $\le X$.
\end{definition}

\begin{theorem}\label{thm:B}
Assume Hypothesis~\ref{hyp:T}, and that $\Pi$ satisfies $\mathrm{QRH}(\Theta)$ for some $\frac12\le\Theta<1$.

Then there is $C$, depending only on $n$, $w$ and $\Theta$, such that for $Y\ge e^2$
\[
\|\Gt(Y)-I\|\le C\Bigl(\frac{m\log Q}{Y^{1-\Theta}}+\frac{m^2\log Q}{Y}\Bigr),
\]
and $X(\Pi)\le C(m\log Q)^{1/(1-\Theta)}$.
\end{theorem}
\begin{proof}
Constants depend only on $n,w,\Theta$. Let $\rho=\frac12+i\gamma$ be a zero of some $L_{ij}$. By $\mathrm{QRH}(\Theta)$ and the functional equation, $1-\Theta\le\operatorname{Re}\rho\le\Theta$, so 
\[
|e^{i\gamma x}|=e^{(\operatorname{Re}\rho-\frac12)x}\le e^{(\Theta-\frac12)x}
\]
for $x\ge0$. Since $g(x)=w(x-L)$ is supported in $(L-1,L+1)$, integrating by parts twice in 
\[
h(\gamma)=\int_{-\infty}^{\infty}g(x)e^{i\gamma x}dx
\]
gives
\[
|h(\gamma)|\le C_1Y^{\Theta-\frac12}(1+|\operatorname{Re}\gamma|)^{-2}.
\]
Summing over zeros in unit intervals $|\operatorname{Re}\gamma-T|\le1$, $T\in\mathbb Z$, and using the zero count for $L_{ij}$ (degree $\le n^2$, analytic conductor $\le Q$),
\[
|Z_{ij}(Y)|\le C_1Y^{\Theta-\frac12}\sum_{T\in\mathbb Z}\frac{C_2\log(Q(|T|+3))}{(1+|T|)^2}\le C_3Y^{\Theta-\frac12}\log Q .
\]
Hence $\|Z(Y)\|\le C_3mY^{\Theta-\frac12}\log Q$. By \eqref{eq:identity} and Lemma~\ref{lem:small-terms},
\[
\|G(Y)-P_w(Y)I\|\le C_3mY^{\Theta-\frac12}\log Q+Cm\log Q+Cm^2Y^{-\frac12}\log Q.
\]
Dividing by $P_w(Y)\ge W_+\sqrt Y$ and using $Y^{-\frac12}\le Y^{\Theta-1}$ gives the first claim. For the second, take $Y^{1-\Theta}=Km\log Q$ with $K$ large enough that the right side is $<1$. Then $\lmin(G(Y))>0$, so the $v_{p,k}$ with $p^k<eY$ span $\C^m$, and $X(\Pi)\le eY=e(Km\log Q)^{1/(1-\Theta)}$.
\end{proof}

\begin{corollary}\label{cor:smo}
Let $\pi\not\cong\pi'$. Assume Hypothesis~\ref{hyp:T} for $(\pi,\pi')$ and GRH for $L(s,\pi\times\pit)$, $L(s,\pi\times\pi'^{\vee})$, $L(s,\pi'\times\pit)$, $L(s,\pi'\times\pi'^{\vee})$.

Then $A_p(\pi)\ne A_p(\pi')$ for some $p\nmid q(\pi)q(\pi')$ with $p\le C(\log Q)^2$.
\end{corollary}
\begin{proof}
Apply Theorem~\ref{thm:B} to $\Pi=(\pi,\pi')$ with $\Theta=\frac12$, so $X(\Pi)\le C(\log Q)^2$. If $A_p(\pi)=A_p(\pi')$ for all unramified $p\le X$, then $v_{p,k}\in\C\,(1,1)^{\mathsf T}$ for all $p^k\le X$, so these vectors do not span $\C^2$ and $X<X(\Pi)$.
\end{proof}

This is the bound of Goldfeld and Hoffstein~\cite{GoldfeldHoffstein} under GRH. Unconditionally, Moreno~\cite{Moreno} proved $Q^A$ for $n=2$ and $e^{A(\log Q)^2}$ for $n\ge3$, and Brumley~\cite{Brumley} proved a bound polynomial in $Q$ for all $n$.

The proof of Theorem~\ref{thm:B} bounds $\|Z(Y)\|$ by $m\max_{i,j}|Z_{ij}(Y)|$, which is sharp only if the off-diagonal entries are aligned. One may expect square-root cancellation.

\begin{conjecture}\label{conj:sqrt}
Assume GRH for all $L_{ij}$. Then for every $\varepsilon>0$ and $Y\ge e^2$,
\[
\|Z(Y)-\Omega(Y)\|\le C_\varepsilon\sqrt m\,(QY)^\varepsilon ,
\]
with $C_\varepsilon$ depending only on $n$, $w$ and $\varepsilon$.
\end{conjecture}

For the characters modulo $q$, the matrix $Z(Y)$ is diagonalized by the characters of $(\mathbb Z/q\mathbb Z)^\times$, and its eigenvalues are essentially $\varphi(q)Y^{-1/2}$ times the errors $\psi_w(Y;q,a)-\psi_w(Y)/\varphi(q)$ in smoothed prime counts in the classes $a$. Conjecture~\ref{conj:sqrt} is then essentially a smoothed form of Montgomery's conjecture $\psi(x;q,a)-x/\varphi(q)\ll_\varepsilon x^{1/2+\varepsilon}q^{-1/2}$, in the form corrected by Friedlander and Granville~\cite{FriedlanderGranville}.

GRH alone gives Conjecture~\ref{conj:sqrt} only on average over directions. Indeed, under GRH each entry of $Z(Y)-\Omega(Y)$ is $O(\log Q)$, so its Hilbert--Schmidt norm is at most $Cm\log Q$, and the root mean square of its eigenvalues is at most $C\sqrt m\,\log Q$. The conjecture asks for the same bound for the largest eigenvalue, that is, in every direction $c\in\C^m$. The missing input is information on correlations between zeros of different $L_{ij}$. For the characters modulo $q$, Kandhil, Languasco and Moree~\cite{KLM} showed that GRH together with a pair correlation conjecture for zeros of Dirichlet $L$-functions implies Montgomery's conjecture, in the corrected form, in almost the whole range of $q$. Numerical data for the characters modulo a prime are given in Appendix~\ref{app:conj}.

Assume Conjecture~\ref{conj:sqrt}, Hypothesis~\ref{hyp:T}, and that all $q(\pi_i)$ divide some $N'$ with $\log N'\le C\log Q$, as for the characters modulo $q$ or for newforms of a fixed level. Then $\|G_{\rm ram}(Y)\|\le Cm\log Q/\sqrt Y$, as in the proof of Lemma~\ref{lem:small-terms}, and the proof of Theorem~\ref{thm:B} gives
\[
\|\Gt(Y)-I\|\le C_\varepsilon\frac{\sqrt m\,(QY)^\varepsilon}{\sqrt Y}+\frac{Cm\log Q}{Y}.
\]
The right side is $<1$ for $Y\ge C_\varepsilon m^{1+\varepsilon}Q^{\varepsilon}$ (with a new $\varepsilon$), so
\[
X(\Pi)\le C_\varepsilon m^{1+\varepsilon}Q^\varepsilon .
\]

\begin{remark}[Bounds towards the Ramanujan conjecture]\label{rem:ramanujan}
Let $\pi$ be unitary cuspidal on $\GL_n(\A)$ and suppose that $L(s,\pi\times\pit)$ satisfies $\mathrm{QRH}(\Theta)$. Then
\[
|\alpha_a(p)|\le p^{\Theta/2}\qquad(p\nmid q(\pi),\ 1\le a\le n).
\]
Indeed, the explicit formula gives $\psi_{\pi\times\pit}(x)=x+O_{\pi,\varepsilon}(x^{\Theta+\varepsilon})$, and since the coefficients are non-negative, 
\[
|\tr A_p(\pi)^k|^2\log p\le\psi_{\pi\times\pit}(p^k)-\psi_{\pi\times\pit}(p^k-1)\ll_{\pi,\varepsilon}p^{k(\Theta+\varepsilon)}
\]
for all $k\ge1$. Hence 
\[
\sum_k\tr A_p(\pi)^kz^k=\sum_a\alpha_a(p)z/(1-\alpha_a(p)z)
\]
converges for $|z|<p^{-\Theta/2-\varepsilon}$, which gives the claim. For $\Theta=\frac12$ the exponent is $\frac14$, weaker than $\vartheta_2=\frac7{64}$ for $n=2$~\cite{KimSarnak}; it is better than $\vartheta_n=\frac12-\frac1{n^2+1}$~\cite{LRS} when $1-\Theta>\frac2{n^2+1}$. No value of $\Theta$ gives the Ramanujan conjecture itself.
\end{remark}
%%%%%%%% end s6.tex

\clearpage
\appendix
%%%%%%%% begin sA.tex
%======================================================
\section{Status of the results}\label{app:status}
In Table~\ref{tab:status}, ``claimed'' means announced or posted by others and not yet independently verified at the time of writing (December 2026).

\begin{table}[H]
\centering\small
\renewcommand{\arraystretch}{1.2}
\begin{tabular}{@{}>{\raggedright\arraybackslash}p{0.53\textwidth}>{\raggedright\arraybackslash}p{0.18\textwidth}>{\raggedright\arraybackslash}p{0.21\textwidth}@{}}
\toprule
Statement & Where & Status\\
\midrule
\multicolumn{3}{@{}l}{\emph{Proved in this paper}}\\
Two-sided criterion for GRH/QRH via $\|Z(Y)\|$ & Prop.~\ref{prop:two-sided} & proved\\
QRH for a Rankin--Selberg family $\iff$ lower bound for $\lmin(G(Y))$ (Theorem~B) & Thm.~\ref{thm:C} & proved (under Hyp.~\ref{hyp:T})\\
QRH for $L(s,\pi)\iff\operatorname{Re}\psi_\pi(x)\ge-C_\varepsilon x^{\Theta+\varepsilon}$ (Theorem~A) & Thm.~\ref{prop:linear} & proved (Ramanujan bound, QRH for $\zeta(s)$)\\
Real zeros excluded by a lower bound alone & Prop.~\ref{prop:split} & proved\\
Polynomial losses are harmless for QRH & Prop.~\ref{prop:loss} & proved\\
QRH $\Rightarrow$ bounds for $X(\Pi)$, effective multiplicity one & Thm.~\ref{thm:B}, Cor.~\ref{cor:smo} & proved (known results recovered)\\
\midrule
\multicolumn{3}{@{}l}{\emph{Claimed by others}}\\
$\zeta(s)$, Dirichlet and finite-order Hecke $L$-functions over $\Q(\sqrt{-3})$ zero-free for $\operatorname{Re}s>\frac78$ & \cite{OpenAI78,OpenAI1112,Kintali,Liu1} & claimed\\
Finite-order Hecke $L$-functions and $\zeta_K$ over all number fields $K$ ($\operatorname{Re}s>0.8749$, resp.\ $\frac{31}{32}$) & \cite{Liu2,CuretonThorner} & claimed\\
Hecke $L$-functions over $\Q(\sqrt{-3})$ of infinity type $\pm1$ zero-free for $\operatorname{Re}s>\frac78$ & \cite{RRB} & claimed\\
RH for $\zeta(s)$ and Dirichlet $L$-functions & \cite{Alpoge} & announced; formal proof of RH for $\zeta(s)$ certified~\cite{LeanFRO}\\
\midrule
\multicolumn{3}{@{}l}{\emph{Deduced here from the claims}}\\
QRH for Artin $L$-functions, incl.\ weight-one forms (Brauer induction) & \S\ref{subsec:deg1}(ii) & conditional on \cite{CuretonThorner}\\
\midrule
\multicolumn{3}{@{}l}{\emph{Expected, not proved}}\\
QRH for Hecke characters of $\Q(\sqrt{-3})$ of infinite order, other infinity types & \S\ref{subsec:deg1} & expectation\\
Steps (1), (4) of the cubic-theta method carry over to $\GL_2$; with a $\GL_2$ comparison estimate, Problem~\ref{prob:cubic-gl2} $\Rightarrow$ QRH for $\GL_2$ with $\pi\not\cong\pi\otimes\chi_{-3}$ & \S\ref{subsec:cubic-gl2}, \S\ref{subsec:gl2-expect} & expectation\\
Reflection formula for $D_m(s)$ & \S\ref{subsec:strategy}(b) & heuristic\\
\midrule
\multicolumn{3}{@{}l}{\emph{Open problems}}\\
Mean-square bound for cubic Gauss sums twisted by $\GL_2$ eigenvalues & Prob.~\ref{prob:cubic-gl2} & open (main problem)\\
Comparison estimate for $\{\pi_F\otimes\eta\}$ (zero density with $c<6$) & \S\ref{subsec:cubic-gl2}, \S\ref{subsec:strategy}(a) & open\\
Thm.~\ref{thm:C} for a finite range of $Y$; no real zeros; Weil positivity for families & Probs.~\ref{prob:qrh-local}, \ref{prob:real}, \ref{prob:positivity} & open\\
$\sum_{p\le x}\lambda_f(p)\log p\ge-Cx^{1-\delta}$ & Prob.~\ref{prob:qrh-gl2} & open\\
\bottomrule
\end{tabular}
\caption{Status of the main statements.}\label{tab:status}
\end{table}
%%%%%%%% end sA.tex

%%%%%%%% begin sB.tex
%======================================================
\section{Numerical experiments}\label{app:numerics}

We report two computations. They are evidence in a limited range, not proofs, and play no role in the rest of the paper. The C programs used (\texttt{rowenergy.c} and \texttt{zmatrix.c}) are available as ancillary files.

\subsection{The mean square in Problem~\ref{prob:cubic-gl2}}\label{app:rowenergy}

Let $F=\Q(\sqrt{-3})$ and $\mathcal O=\mathbb Z[\omega]$. For primary $c$ let
\[
g(c)=\sum_{d\bmod c}\Bigl(\frac dc\Bigr)_3e\Bigl(\operatorname{tr}_{F/\Q}\frac d{c\sqrt{-3}}\Bigr),
\]
and for squarefree $c$ put $\gamma_2(c)=g(c)\mathrm N(c)^{-1/2}$, so $|\gamma_2(c)|=1$. We computed
\[
S(Z)=\sum_{0<\mathrm N(m)\le Z}|B_m(Z)|^2,\qquad B_m(Z)=\sum_ca_c\Bigl(\frac mc\Bigr)_3,\qquad a_c=\frac{\gamma_2(c)\lambda(c)}{\mathrm N(c)^{1/2}}V\Bigl(\frac{\mathrm N(c)}Z\Bigr),
\]
where $m$ runs over all non-zero elements of $\mathcal O$, and $c$ runs over squarefree $c\equiv1\bmod3$ prime to $2\cdot3\cdot11$. Here $V$ is smooth, with $V=1$ on $[0,1]$ and $V=0$ on $[2,\infty)$, and $\lambda$ is multiplicative. We used four choices of $\lambda$:
\begin{itemize}
\item $\lambda=\lambda_{\pi_F}$ for the base change to $F$ of the newform of the elliptic curve 11a1. Thus $\lambda(\varpi)=a_p/\sqrt p$ for $\varpi\mid p$ split, and $\lambda(p)=a_p^2/p-2$ for $p$ inert. This is the setting of Problem~\ref{prob:cubic-gl2};
\item $\lambda=1$, the analogue for $\GL_1$;
\item $\lambda(c)=2^{\omega(c)}$, the divisor function of $\mathbf 1\boxplus\mathbf 1$;
\item random signs $\lambda(\varpi)=\pm1$, as a control.
\end{itemize}
As checks, $|\gamma_2(\varpi)|=1$ for all primes $\varpi$, the twisted multiplicativity \eqref{eq:gauss} holds for $200$ composite $c$, and the computed $a_p$ of 11a1 agree with the known values, all to within $10^{-13}$ where applicable.

The diagonal terms give $D(Z)=\#\{m:0<\mathrm N(m)\le Z\}\cdot\sum_c|a_c|^2$, which is of size $Z\log Z$. Table~\ref{tab:rowenergy} lists $S(Z)/D(Z)$, and the share of $S(Z)$ coming from the rows with $m$ a cube, for which $(m/c)_3=1$ whenever $(m,c)=1$.

\begin{table}[H]
\centering\small
\renewcommand{\arraystretch}{1.15}
\begin{tabular}{@{}r r cccc cc@{}}
\hline
& & \multicolumn{4}{c}{$S(Z)/D(Z)$} & \multicolumn{2}{c}{cube rows (\% of $S$)}\\
$Z$ & $S(Z)$, 11a1 & 11a1 & $\lambda=1$ & $2^{\omega}$ & random & 11a1 & $\lambda=1$\\\hline
$1\,000$ & $8.33\cdot10^3$ & 0.947 & 0.975 & 0.947 & 0.952 & 0.20 & 3.4\\
$4\,000$ & $3.83\cdot10^4$ & 0.957 & 0.989 & 0.954 & 0.955 & 0.009 & 2.9\\
$16\,000$ & $1.72\cdot10^5$ & 0.963 & 1.004 & 0.976 & 0.951 & 0.008 & 2.7\\
$64\,000$ & $7.65\cdot10^5$ & 0.963 & 1.027 & 1.001 & 0.948 & 0.004 & 2.5\\
$100\,000$ & $1.23\cdot10^6$ & 0.962 & 1.019 & 0.988 & 0.948 & 0.004 & 2.2\\\hline
\end{tabular}
\caption{Mean square of the rows in Problem~\ref{prob:cubic-gl2}, divided by the diagonal.}\label{tab:rowenergy}
\end{table}

For 11a1 the ratio $S(Z)/D(Z)$ stays near $0.96$. A least-squares fit over $10^3\le Z\le10^5$ gives exponent $1.08$ for $S(Z)$ and $1.00$ for $S(Z)/\sum_c|a_c|^2$, the difference being the factor $\log Z$. Thus in this range $S(Z)$ behaves like $Z\log Z$, that is, $E=1$ up to logarithms, compared with $E<\frac76$ required in Problem~\ref{prob:cubic-gl2} and $E=\frac43$ from \eqref{eq:ls3}. The values for the random signs are almost the same, and the sextic and quadratic symbols in place of $(m/c)_3$ give ratios $0.95$--$0.97$ for 11a1. For $\lambda=1$ and $\lambda=2^\omega$ the cube rows carry $2$--$5\%$ of $S(Z)$, reflecting the pole of $\sum_cg(c)\mathrm N(c)^{-s}$ at $s=\frac43$; for 11a1 they carry less than $0.2\%$, with no sign of growth. These data concern step~(3) of \S\ref{sec:cubic} only, and say nothing about the comparison estimate of step~(2).

\subsection{Conjecture~\ref{conj:sqrt} for the characters modulo a prime}\label{app:conj}

Let $q$ be prime and let $\Pi$ consist of the $m=q-1$ characters modulo $q$. Then $G_{\rm ram}(Y)$ is a scalar matrix, and by \eqref{eq:identity} the eigenvalues of $\Omega(Y)-Z(Y)$ are
\[
d_a(Y)=(q-1)\,S_a(Y)-P_w(Y)+g_{\rm ram}(Y)\qquad(a\in(\mathbb Z/q\mathbb Z)^\times),
\]
with
\[
S_a(Y)=\sum_{\substack{p^k\equiv a\bmod q\\ p\ne q}}\frac{w(k\log p-\log Y)\log p}{p^{k/2}},
\]
where $g_{\rm ram}(Y)$ is the contribution of the powers of $q$. So $\|\Omega(Y)-Z(Y)\|=\max_a|d_a(Y)|$ can be computed from primes alone. We took $w(u)=e^{-1/(1-u^2)}$ on $(-1,1)$ and $Y=2^jq/4\ge q$ up to $Y\le3\cdot10^8$. Table~\ref{tab:conj} gives the results.

\begin{table}[H]
\centering\small
\renewcommand{\arraystretch}{1.15}
\begin{tabular}{@{}r r cccc@{}}
\hline
$q$ & $m$ & $\mathcal N/\sqrt m$ & $\mathcal N/(\sqrt m\log q)$ & $\mathcal N/m$ & $\mathrm{rms}_a\,d_a(Y)/\sqrt{m\log q}$\\\hline
$101$ & $100$ & 2.22 & 0.48 & 0.22 & 0.24--0.30\\
$1\,009$ & $1\,008$ & 3.15 & 0.46 & 0.099 & 0.29--0.32\\
$10\,007$ & $10\,006$ & 4.25 & 0.46 & 0.043 & 0.32--0.33\\
$100\,003$ & $100\,002$ & 5.84 & 0.51 & 0.019 & 0.33--0.34\\\hline
\end{tabular}
\caption{The characters modulo a prime $q$. Here $\mathcal N=\max_Y\|\Omega(Y)-Z(Y)\|$ over $q\le Y\le3\cdot10^8$; the last column gives the range over $Y$.}\label{tab:conj}
\end{table}

As $m$ grows by a factor $10^3$, the ratio $\|\Omega-Z\|/\sqrt m$ grows by a factor $2.6$, while $\|\Omega-Z\|/m$ decreases. In this range $\max_Y\|\Omega(Y)-Z(Y)\|\approx0.5\sqrt m\log q$, and the root mean square of the $d_a(Y)$ is about $0.3\sqrt{m\log q}$ for every $Y$. This is consistent with Conjecture~\ref{conj:sqrt}, and in this range even with the bound $C\sqrt m\log Q$.
%%%%%%%% end sB.tex

%%%%%%%% begin s7.tex
%======================================================
\section*{Acknowledgements}
\addcontentsline{toc}{section}{Acknowledgements}
This work is partially supported by the JSPS, KAKENHI Grant Number 24K06697. This note was written with the assistance of Claude (Anthropic). Claude  was used for literature search, for drafting and editing the text, and for the numerical code in Appendix B.  All mathematical statements and proofs were checked by the author, who takes full responsibility for them. Corrections and comments are welcome.
%%%%%%%% end s7.tex

%%%%%%%% begin biblio.tex

%%%%%%%% end biblio.tex

\bigskip
\noindent\textsc{Keiju Sono}\\
Kanto Gakuin University, Kanazawa, Yokohama, Kanagawa, Japan\\
\textit{E-mail address:} \texttt{sono@kanto-gakuin.ac.jp}

\begin{thebibliography}{99}\small
\setlength{\itemsep}{0pt}\raggedright
\providecommand{\doi}[1]{\href{https://doi.org/#1}{doi:#1}}
\providecommand{\arxiv}[1]{\href{https://arxiv.org/abs/#1}{arXiv:#1}}

\bibitem{Alpoge} L.~Alp{\"o}ge, [Untitled note announcing proofs of the Riemann hypothesis and of GRH for Dirichlet $L$-functions], 20 November 2026, \url{https://alpo.ge/remark.pdf}. The accompanying Lean~4 formalization is distributed from \url{https://alpo.ge}. The note sketches the method; it contains no written proof.

\bibitem{BSV} N.~Bergeron, M.~H.~\c{S}eng\"un, A.~Venkatesh, Torsion homology growth and cycle complexity of arithmetic manifolds, Duke Math.\ J.\ \textbf{165} (2016), no.~9, 1629--1693, \doi{10.1215/00127094-3450429}.

\bibitem{BombieriLagarias} E.~Bombieri, J.~C.~Lagarias, Complements to Li's criterion for the Riemann hypothesis, J.\ Number Theory \textbf{77} (1999), 274--287.

\bibitem{BFH} B.~Brubaker, S.~Friedberg, J.~Hoffstein, Cubic twists of $\mathrm{GL}(2)$ automorphic $L$-functions, Invent.\ Math.\ \textbf{160} (2005), no.~1, 31--58, \doi{10.1007/s00222-004-0398-8}.

\bibitem{Brumley} F.~Brumley, Effective multiplicity one on $\GL_N$ and narrow zero-free regions for Rankin--Selberg $L$-functions, Amer.\ J.\ Math.\ \textbf{128} (2006), no.~6, 1455--1474, \arxiv{math/0306052}.

\bibitem{Bump} D.~Bump, \emph{Automorphic Forms and Representations}, Cambridge Stud.\ Adv.\ Math., vol.~55, Cambridge University Press, Cambridge, 1997.

\bibitem{BGH} D.~Bump, D.~Ginzburg, J.~Hoffstein, The symmetric cube, Invent.\ Math.\ \textbf{125} (1996), 413--449, \doi{10.1007/s002220050082}.

\bibitem{Caraiani} A.~Caraiani, Local-global compatibility and the action of monodromy on nearby cycles, Duke Math.\ J.\ \textbf{161} (2012), no.~12, 2311--2413, \doi{10.1215/00127094-1723706}.

\bibitem{ConnesConsani} A.~Connes, C.~Consani, Weil positivity and trace formula, the archimedean place, preprint (2020), \arxiv{2006.13771}.

\bibitem{CuretonThorner} D.~Cureton, J.~Thorner, A quasi-Riemann hypothesis for Dedekind zeta functions, Hexagon preprint hexagon:2610.00200v2 (October 2026), \url{https://hexagonmath.org/2610.00200v2}. According to the preprint, its results were proved and formalized in Lean with AxiomProver, and its text is partly AI-generated.

\bibitem{Deligne} P.~Deligne, La conjecture de Weil.~I, Inst.\ Hautes \'Etudes Sci.\ Publ.\ Math.\ \textbf{43} (1974), 273--307.

\bibitem{DunnRadziwill} A.~Dunn, M.~Radziwi\l\l, Bias in cubic Gauss sums: Patterson's conjecture, Ann.\ of Math.\ (2) \textbf{200} (2024), no.~3, 967--1057, \arxiv{2109.07463}.

\bibitem{Flath} D.~Flath, Decomposition of representations into tensor products, in: \emph{Automorphic Forms, Representations and $L$-Functions} (Corvallis, OR, 1977), Part~1, Proc.\ Sympos.\ Pure Math., vol.~33, Amer.\ Math.\ Soc., Providence, RI, 1979, pp.~179--183.

\bibitem{FriedlanderGranville} J.~Friedlander, A.~Granville, Limitations to the equi-distribution of primes~I, Ann.\ of Math.\ (2) \textbf{129} (1989), no.~2, 363--382.

\bibitem{GoldfeldHoffstein} D.~Goldfeld, J.~Hoffstein, On the number of Fourier coefficients that determine a modular form, in: \emph{A Tribute to Emil Grosswald: Number Theory and Related Analysis}, Contemp.\ Math., vol.~143, Amer.\ Math.\ Soc., Providence, RI, 1993, pp.~385--393, \doi{10.1090/conm/143/01006}.

\bibitem{GHL} D.~Goldfeld, J.~Hoffstein, D.~Lieman, Appendix: An effective zero-free region, Ann.\ of Math.\ (2) \textbf{140} (1994), no.~1, 177--181, \doi{10.2307/2118544}; appendix to J.~Hoffstein, P.~Lockhart, Coefficients of Maass forms and the Siegel zero, ibid., 161--176, \doi{10.2307/2118543}.

\bibitem{GoldmakherLouvel} L.~Goldmakher, B.~Louvel, A quadratic large sieve inequality over number fields, Math.\ Proc.\ Cambridge Philos.\ Soc.\ \textbf{154} (2013), no.~2, 193--212, \doi{10.1017/S0305004112000370}.

\bibitem{Greenberg} R.~Greenberg, Iwasawa theory for elliptic curves, in: \emph{Arithmetic Theory of Elliptic Curves} (Cetraro, 1997), Lecture Notes in Math., vol.~1716, Springer, Berlin, 1999, pp.~51--144.

\bibitem{HLTT} M.~Harris, K.-W.~Lan, R.~Taylor, J.~Thorne, On the rigid cohomology of certain Shimura varieties, Res.\ Math.\ Sci.\ \textbf{3} (2016), Paper No.~37.

\bibitem{HeathBrownQuadratic} D.~R.~Heath-Brown, A mean value estimate for real character sums, Acta Arith.\ \textbf{72} (1995), 235--275.

\bibitem{HeathBrownCubic} D.~R.~Heath-Brown, Kummer's conjecture for cubic Gauss sums, Israel J.\ Math.\ \textbf{120} (2000), 97--124.

\bibitem{HoffsteinRamakrishnan} J.~Hoffstein, D.~Ramakrishnan, Siegel zeros and cusp forms, Internat.\ Math.\ Res.\ Notices \textbf{1995}, no.~6, 279--308.

\bibitem{IK} H.~Iwaniec, E.~Kowalski, \emph{Analytic Number Theory}, Amer.\ Math.\ Soc.\ Colloq.\ Publ., vol.~53, Amer.\ Math.\ Soc., Providence, RI, 2004.

\bibitem{JPSS} H.~Jacquet, I.~I.~Piatetski-Shapiro, J.~A.~Shalika, Rankin--Selberg convolutions, Amer.\ J.\ Math.\ \textbf{105} (1983), no.~2, 367--464, \doi{10.2307/2374264}.

\bibitem{Ji} X.~Ji, Proof of the quasi Riemann hypothesis using $\mathbb Q[i]$, preprint (2026), \arxiv{2611.16665}.

\bibitem{KLM} N.~Kandhil, A.~Languasco, P.~Moree, Pair correlation of zeros of Dirichlet $L$-functions: a possible path towards the conjectures of Chowla, Elliott--Halberstam and Montgomery, Math.\ Ann.\ (2026), published online, \doi{10.1007/s00208-026-03383-y}, \arxiv{2411.19762}.

\bibitem{KimSarnak} H.~H.~Kim, P.~Sarnak, Refined estimates towards the Ramanujan and Selberg conjectures, Appendix~2 to H.~H.~Kim, Functoriality for the exterior square of $\GL_4$ and the symmetric fourth of $\GL_2$, J.\ Amer.\ Math.\ Soc.\ \textbf{16} (2003), no.~1, 139--183.

\bibitem{Kintali} S.~Kintali, A short proof of the quasi-Riemann hypothesis, unpublished manuscript, 7 October 2026, \url{https://shivakintali.github.io/papers/QRH.pdf}.

\bibitem{LanglandsBC} R.~P.~Langlands, \emph{Base Change for $\mathrm{GL}(2)$}, Ann.\ of Math.\ Stud., vol.~96, Princeton Univ.\ Press, Princeton, NJ, 1980.

\bibitem{LeanFRO} Lean FRO and Mathlib Initiative, Lean verification of the Riemann Hypothesis (joint statement), Lean community blog, 21 November 2026, \url{https://leanprover-community.github.io/blog/posts/riemann-hypothesis/}.

\bibitem{DensityGLn} J.~D.~Lichtman, A.~Pascadi, Density theorems for $\GL_n$ via Rankin--Selberg $L$-functions, preprint (2024), \arxiv{2408.13682}.

\bibitem{Liu1} B.~Liu, Improved zero-free half-planes for the quasi-Riemann hypothesis, preprint (2026), \arxiv{2610.12234}.

\bibitem{Liu2} B.~Liu, Zero-free half-planes for Hecke $L$-functions over number fields and quasi-Riemann hypothesis, preprint (2026), \arxiv{2610.26835v2}.

\bibitem{LRS} W.~Luo, Z.~Rudnick, P.~Sarnak, On the generalized Ramanujan conjecture for $\GL(n)$, in: \emph{Automorphic Forms, Automorphic Representations, and Arithmetic} (Fort Worth, TX, 1996), Part~2, Proc.\ Sympos.\ Pure Math., vol.~66, Amer.\ Math.\ Soc., Providence, RI, 1999, pp.~301--310.

\bibitem{MoeglinWaldspurger} C.~M\oe glin, J.-L.~Waldspurger, Le spectre r{\'e}siduel de $\mathrm{GL}(n)$, Ann.\ Sci.\ {\'E}cole Norm.\ Sup.\ (4) \textbf{22} (1989), no.~4, 605--674, \doi{10.24033/asens.1595}.

\bibitem{Moore} B.~Moore, Effective generation of Hecke algebras and explicit estimates of Sato--Tate type, preprint (2023), \arxiv{2312.03021}.

\bibitem{Moreno} C.~J.~Moreno, Analytic proof of the strong multiplicity one theorem, Amer.\ J.\ Math.\ \textbf{107} (1985), no.~1, 163--206, \doi{10.2307/2374461}.

\bibitem{OpenAI78} OpenAI, The Quasi-Riemann Hypothesis: A Zero-Free Half-Plane $\operatorname{Re}s>7/8$, unpublished manuscript dated 30 September 2026, released 6 October 2026, \url{https://github.com/openai/math}.

\bibitem{OpenAI1112} OpenAI, The Quasi-Riemann Hypothesis, unpublished companion manuscript dated 5 October 2026, released 6 October 2026, \url{https://github.com/openai/math}.

\bibitem{RamakrishnanWang} D.~Ramakrishnan, S.~Wang, On the exceptional zeros of Rankin--Selberg $L$-functions, Compositio Math.\ \textbf{135} (2003), 211--244, \arxiv{math/0108054}.

\bibitem{riemannrev} riemann-rev: A map, a guide and a verification dashboard for the formal proof announced by L.~Alp{\"o}ge, third-party website, \url{https://github.com/nasqret/riemann-rev}, accessed December 2026. The site describes itself as not a proof, not a referee report and not an endorsement.

\bibitem{RRB} M.~O.~Rubinstein, M.~Restrepo Borrero, A zero-free strip for the $L$-functions of the elliptic curves $y^2=x^3+d$: the $11/12$ method and its extension to $7/8$, preprint (2026), text prepared with OpenAI Astra-6 and Claude Opus~5.5, hexagon:2610.00220, \url{https://github.com/mrubinst/L-function_zero_free_strips}.

\bibitem{SarnakRamanujan} P.~Sarnak, Notes on the generalized Ramanujan conjectures, in: \emph{Harmonic Analysis, the Trace Formula, and Shimura Varieties}, Clay Math.\ Proc., vol.~4, Amer.\ Math.\ Soc., Providence, RI, 2005, pp.~659--685.

\bibitem{Scholze} P.~Scholze, On torsion in the cohomology of locally symmetric varieties, Ann.\ of Math.\ (2) \textbf{182} (2015), no.~3, 945--1066, \doi{10.4007/annals.2015.182.3.3}.

\bibitem{Shahidi} F.~Shahidi, On certain $L$-functions, Amer.\ J.\ Math.\ \textbf{103} (1981), no.~2, 297--355, \doi{10.2307/2374219}.

\bibitem{Weil52} A.~Weil, Sur les ``formules explicites'' de la th{\'e}orie des nombres premiers, Comm.\ S{\'e}m.\ Math.\ Univ.\ Lund \textbf{1952}, Tome suppl{\'e}mentaire (d{\'e}di{\'e} {\`a} M.~Riesz), 252--265.

\bibitem{Weil72} A.~Weil, Sur les formules explicites de la th{\'e}orie des nombres, Izv.\ Akad.\ Nauk SSSR Ser.\ Mat.\ \textbf{36} (1972), 3--18.

\bibitem{Widder} D.~V.~Widder, \emph{The Laplace Transform}, Princeton Math.\ Ser., vol.~6, Princeton University Press, Princeton, NJ, 1941.
\end{thebibliography}
\end{document}